\documentclass[11pt,reqno]{amsart}
\usepackage[T1]{fontenc}
\usepackage{lmodern,amssymb,mathrsfs,microtype}
\usepackage[letterpaper,margin=1in]{geometry}
\usepackage{needspace}
\numberwithin{equation}{section}
\usepackage[hidelinks]{hyperref}
\newtheorem{theorem}{Theorem}[section]
\newtheorem{proposition}[theorem]{Proposition}
\newtheorem{corollary}[theorem]{Corollary}
\newtheorem{lemma}[theorem]{Lemma}
\theoremstyle{remark}
\newtheorem*{remark}{Remark}
\newcommand{\C}{\mathbb C}
\newcommand{\Tr}{\operatorname{Tr}}
\newcommand{\End}{\operatorname{End}}
\newcommand{\Q}{\mathbb Q}
\newcommand{\Z}{\mathbb Z}
\newcommand{\T}{\mathbb T}
\newcommand{\F}{\overline{\mathbb Q}}
\newcommand{\PP}{\mathcal P}
\newcommand{\GrVec}{\mathrm{Vec}}
\title[Rigidity phenomena for weighted graphs of commuting-square subfactors]{Rigidity phenomena for weighted graphs \\ of commuting-square subfactors}
\author{Remus Nicoar\u a}
\address[Remus Nicoar\u a]{Department of Mathematics, University of Tennessee, Knoxville}
\author{Sorin Popa}
\address[Sorin Popa]{Department of Mathematics, University of California, Los Angeles}
\date{November 29, 2026}
\hypersetup{pdftitle={Rigidity phenomena for weighted graphs of commuting-square subfactors},pdfauthor={Remus Nicoar\u{a} and Sorin Popa}}
\begin{document}
\begin{abstract}
Let $(\Gamma, \Gamma')$ run over all pairs consisting of the principal and dual principal graphs of subfactors arising from Markov cells.
We show that for each fixed Jones index and each $n\geq 1$, the truncations $(\Gamma(n), \Gamma'(n))$ of $(\Gamma, \Gamma')$ at level $n$
represent only finitely many isomorphism classes, and only finitely many assignments of standard
vertex weights occur on each pair. Even as the index varies, the full weighted graph pairs
form at most countably many isomorphism classes. Other related results are obtained. 


\end{abstract}
\maketitle
\section{Introduction}

Let $N\subset M$ be an extremal inclusion of $\mathrm{II}_1$ factors of finite Jones index $[M:N]=\lambda^{-1}$, and let
\[
 M_{-1}=N\subset M_0=M\subset M_1\subset M_2\subset\cdots
\]
be its tower of basic constructions. The possible values of $\lambda^{-1}$ form the
\emph{Jones spectrum} $\mathcal J=\{4\cos^2(\pi/k):k=3,4,\ldots\}\cup[4,\infty)$ \cite{J83}.
The \emph{standard invariant}
$\mathcal G_{N\subset M}$ is the lattice of inclusions of the higher relative
commutants $M_i'\cap M_j$, with their traces, conditional expectations and Jones
projections. Its first two rows determine the lattice (see, e.g., \cite[\S1.3.7]{Pa}).
We also view the standard invariants $\mathcal G_{N\subset M}$ as abstract objects, as axiomatized in
\cite{Axiomat}.

The inclusions within these rows give the principal graph $\Gamma=\Gamma_{N\subset M}$ and
the dual principal graph $\Gamma'=\Gamma'_{N\subset M}$, both pointed bipartite graphs.
Their standard weight vectors $\vec u$ and $\vec u'$ are given by the
square roots of the indices of the corresponding irreducible inclusions in the
Jones tower \cite[Proposition~1.4 and Corollary~1.7]{Axiomat},
\cite[\S2.3]{WRep}. We call $(\Gamma,\Gamma')$ the \emph{standard graph pair} and
$\big((\Gamma,\vec u),(\Gamma',\vec u')\big)$ the \emph{weighted standard graph pair}.

Following \cite[\S6.3]{WRep}, write $\mathscr G$ for the family of standard
$\lambda$-lattices, with $\lambda^{-1}\in\mathcal J$, and $\mathscr G(M)$ for those realized
by extremal finite-index subfactors of $M$.
Let $R$ denote the hyperfinite $\mathrm{II}_1$ factor. We establish in this paper some rigidity properties of the functor
\[
 \mathscr C\longrightarrow\mathscr G(R),\qquad
 \mathcal C\longmapsto\mathcal G_{N(\mathcal C)\subset M(\mathcal C)},
\]
where $\mathscr C$ denotes the family of tracial finite-dimensional Markov commuting squares (called for simplicity Markov cells hereafter)   
and for a given $\mathcal C\in \mathscr C$ one denotes by $N(\mathcal C)\subset M(\mathcal C)$ the hyperfinite subfactor associated to $\mathcal C$. 
More precisely, we prove that for any $\lambda^{-1}\in \mathcal J$ and any $n$, only finitely many truncations  at level $n$ of weighted standard graph pairs 
of subfactors of the form $N(\mathcal C)\subset M(\mathcal C)$ can occur. 
One should note that while for finite depth subfactors of the form $N(\mathcal C) \subset M(\mathcal C)$ 
several finiteness results  have already been obtained (see notably \cite{HN}, \cite{BN2}),  our results cover infinite depth subfactors 
as well.  In fact, our main interest all along has been the infinite depth case,  for which such truncation rigidity phenomena are somewhat surprising.


To state our results in more detail, let us recall some definitions and notations. 
Following the terminology used in \cite[\S2.9]{WRep}, a  \emph{Markov cell} $\mathcal C$  is a ``square'' of tracial W$^*$-inclusions 
\begin{equation}\label{eq:square}
 \mathcal C=\left(\begin{array}{ccc}
 A_{1,0}&\subset&A_{1,1}\\
 \cup&&\cup\\
 A_{0,0}&\subset&A_{0,1}
 \end{array},\,\tau\right),
\end{equation}
where the $A_{i,j}$ are finite-dimensional $W^*$-algebras, the inclusions are
unital, and $\tau$ is a faithful normalized trace on $A_{1,1}$. The
$\tau$-preserving conditional expectations satisfy
$E_{A_{1,0}}E_{A_{0,1}}=E_{A_{0,0}}$ (the {\it commuting-square} condition), and
$\operatorname{span}(A_{1,0}A_{0,1})=A_{1,1}$ ({\it nondegeneracy}). We consider
cells whose four inclusion graphs are connected and whose inclusions are
Markov with respect to $\tau$. We take the horizontal index greater than one
so that the row limits are $\mathrm{II}_1$ factors.

Recall that a tracial W$^*$-inclusion $(Q\subset P,\tau)$ is Markov if it has an
orthonormal basis $\{m_j\}$ over $Q$ such that $\sum_j m_jm_j^*\in\C1$.
For finite-dimensional $Q, P$ we denote by  
$\Lambda=\Lambda_{Q\subset P}$ the inclusion graph, viewed also as an inclusion matrix  with rows indexed by
the simple summands of $Q$.  In this case, $Q\subset P$ is Markov precisely when the traces
of minimal projections in the summands of $P$ form a Perron--Frobenius
eigenvector of $\Lambda^t\Lambda$ \cite{J83,Pa}. In a nondegenerate commuting
square with connected inclusion graphs, the Markov property for one inclusion
implies it for the others \cite[\S2.9]{WRep}. Moreover,
\[
 \|\Lambda_{A_{0,0}\subset A_{1,0}}\|
 =\|\Lambda_{A_{0,1}\subset A_{1,1}}\|,\qquad
 \|\Lambda_{A_{0,0}\subset A_{0,1}}\|
 =\|\Lambda_{A_{1,0}\subset A_{1,1}}\|.
\]
We call the inclusion graph of
$A_{0,0}\subset A_{1,0}$ the \emph{root graph} of $\mathcal C$ and denote it
by $\Lambda_{\mathcal C}$. We write $\mathscr C_\Lambda$ for the Markov cells with root graph $\Lambda$.

Iterating the Jones basic construction along the two rows of
\eqref{eq:square} gives the sequence of Markov cells
\begin{equation}\label{eq:horizontal-tower}
\setlength{\arraycolsep}{3pt}
\begin{array}{@{}*{11}{c}@{}}
 A_{1,0}&\subset&A_{1,1}&\overset{e_1^{\mathrm h}}{\subset}&A_{1,2}&\overset{e_2^{\mathrm h}}{\subset}&A_{1,3}&\subset&\cdots&\nearrow&A_{1,\infty}\\
 \cup&&\cup&&\cup&&\cup&&&&\cup\\
 A_{0,0}&\subset&A_{0,1}&\overset{e_1^{\mathrm h}}{\subset}&A_{0,2}&\overset{e_2^{\mathrm h}}{\subset}&A_{0,3}&\subset&\cdots&\nearrow&A_{0,\infty}.
\end{array}
\end{equation}
Here $A_{i,j+1}=\langle A_{i,j},e_j^{\mathrm h}\rangle$ for $i=0,1$ and
$j\ge1$, where $e_j^{\mathrm h}$ is the common horizontal Jones projection
for $A_{i,j-1}\subset A_{i,j}$. The row limits
$A_{i,\infty}=(\bigcup_{j\ge0}A_{i,j})''$ give the extremal hyperfinite
subfactor $N(\mathcal C)=A_{0,\infty}\subset A_{1,\infty}=M(\mathcal C)$.
Its Jones index is $\lambda^{-1}=\|\Lambda_{\mathcal C}\|^2$
\cite[\S2.9]{WRep}.

Computing the standard invariant $\mathcal G_{N(\mathcal C)\subset M(\mathcal C)}$
from the isomorphism class of $\mathcal C$ is in general difficult, even if one only asks 
for its weighted standard graph pair \cite[\S\S6.2.1(b), 6.3.1]{WRep}.

One should point out in this respect that even if we fix a connected finite bipartite graph
$\Lambda$, there may be continuously many nonisomorphic Markov cells $\mathcal C_\alpha$
with $\Lambda_{\mathcal C_\alpha}=\Lambda$ for all $\alpha$. For instance, spin model Markov
cells arising from pairs of orthogonal maximal abelian $*$-subalgebras of $M_k(\C)$
\cite[\S4.1]{Orth} have root graph equal to  the star $K_{1,k}$, while already for $k=7$ there
is a one-parameter family containing continuously many nonisomorphic Markov cells
\cite{Pet}. Thus, a priori, even for a fixed root graph $\Lambda$, the standard
invariants $\mathcal G_{N(\mathcal C_\alpha)\subset M(\mathcal C_\alpha)}$ may differ,
as may the corresponding weighted standard graph pairs. 

By the \emph{data of a Markov cell} we will mean the four corner algebras up
to isomorphism, the four inclusion matrices with compatible labels for their
simple summands, and the trace on $A_{1,1}$. These data prescribe the
multiplicities on each side of \eqref{eq:square}. But the relative position of
$A_{1,0}$ and $A_{0,1}$ inside $A_{1,1}$ can still vary.

For a cell $\mathcal C\in\mathscr C$, abbreviate its subfactor to $N\subset M$,
put $\delta=\lambda^{-1/2}$, and denote the two rows of its standard invariant by
\begin{equation}\label{eq:rows}
 \PP_{n,+}=N'\cap M_{n-1},\qquad
 \PP_{n,-}=M'\cap M_n\qquad(n\geq 0).
\end{equation}
Let $v$ label a matrix summand at level $n$. In the symmetric normalization its vertex weight is
\begin{equation}\label{eq:weight}
                 d(v)=\delta^n\tau(p),
\end{equation}
where $p$ is a minimal projection in that summand \cite[\S2.3 and Theorem~3.10.1]{WRep}.
Let $e$ be the Jones projection at level $n+2$. The projection $pe$ represents the same
vertex at that level, and the Markov property gives $\tau(pe)=\delta^{-2}\tau(p)$.
Thus $\delta^{n+2}\tau(pe)=\delta^n\tau(p)$ (by the Pimsner--Popa $2$-periodicity
in the Jones tower, see \cite[Proposition~1.5]{PPEntropy}, \cite[Corollary~1.7]{Axiomat}).
The weight $d(v)$ is therefore independent of the occurrence of $v$. It is the statistical dimension of
the corresponding irreducible bimodule, and both roots have weight one.

Write $P=(\Gamma,\Gamma')$ for the weighted standard graph pair and $P(n)=(\Gamma(n),\Gamma'(n))$
for its truncation at level $n$ (see \cite[Corollary~1.7 and \S4]{Axiomat}).
In each graph the truncation is the induced subgraph on the vertices at distance at most
$n$ from its root, with the inherited weights and edge multiplicities.
Two such ordered pairs are isomorphic if their corresponding graphs are isomorphic as
rooted graphs, with vertex weights and edge multiplicities preserved. Agreement through step $n$ means $P(n)\simeq Q(n)$. We specify
explicitly when the weights are omitted.

\Needspace{5\baselineskip}
\begin{theorem}\label{th:main}
Let $N\subset M$ range over the subfactors arising from Markov cells $\mathcal C\in\mathscr C$.
\begin{enumerate}
\item[\textup{(i)}] For every fixed Jones index $\lambda^{-1}\in\mathcal J$ and every integer $n\ge 0$, only finitely many
isomorphism classes of weighted truncations $(\Gamma(n),\Gamma'(n))$ occur.
\item[\textup{(ii)}] There are at most countably many isomorphism classes of full weighted
standard graph pairs $(\Gamma,\Gamma')$, even as $\lambda^{-1}$ ranges over $\mathcal J$.
\item[\textup{(iii)}] Fix the four corner algebras, their inclusion matrices and the trace.
Let $\mathscr P_\infty$ be the set of isomorphism classes of weighted standard
graph pairs of infinite-depth subfactors arising from Markov cells with these
data. For each $P\in\mathscr P_\infty$ and $n\ge0$, there exist
$Q\in\mathscr P_\infty$ and an integer $m\ge n$ such that
\[
 P(n)\simeq Q(n)
 \qquad\text{and}\qquad
 \{S\in\mathscr P_\infty:S(m)\simeq Q(m)\}=\{Q\}.
\]
\end{enumerate}
\end{theorem}

\begin{remark}
The countable bound in \textup{(ii)} is attained already at index $16$.
Proposition~\ref{pr:many} uses tensor products of the dihedral subfactors of index
four studied in \cite{PopaGroups,Pa,IK}. We fix the factor with principal graph
$D_\infty$ and vary the second factor through the graphs $D_{L+2}^{(1)}$, $L\ge2$, all of which can be obtained from Markov cells by \cite{BuHad}.
The four corner algebras, their inclusion matrices and the trace stay fixed.
The products are irreducible of infinite depth and have pairwise nonisomorphic
principal graphs. Let $P$ be the weighted standard graph pair of the product of two
$D_\infty$ examples. At each step $n$, every member with $L>n$ agrees with $P$
through that step. Thus for this $P$ and any $Q,m$ as in
\textup{(iii)}, one has $Q(n)\simeq P(n)$ and $Q(m)\not\simeq P(m)$.
\end{remark}

For an unweighted graph the finiteness in (i) already follows from the index. Indeed, its
adjacency matrix $D$ satisfies $Dd=\delta d$. If $m_{vw}$ denotes an edge multiplicity, then
$(D^2d)(v)\geq d(v)\sum_w m_{vw}^2$, so
\begin{equation}\label{eq:degree}
                       \sum_w m_{vw}^2\leq \lambda^{-1}.
\end{equation}

But at infinite depth the weights may contain further information. For example, outside the class of subfactors arising from
Markov cells there are irreducible inclusions of the same index with the same
unweighted standard graph pair, for which the standard weights on the principal graph
already take continuum many values at step two (Proposition~\ref{pr:outside}).

To prove part (i) of the theorem, we first use Ocneanu compactness to place each relative commutant in one column
of the finite-dimensional grid. Factoriality of the row limits gives the scalar
expectations in Lemma~\ref{lem:scalar}. From this point on, the proof of (i) is
purely algebraic. If $p\in\PP_{2a,+}$ is a projection and $t$ is the vector of
minimal traces on $A_{0,0}$, comparison of the ranks of its components gives a nonnegative
integral matrix $T$ satisfying
\[
                            Tt=\lambda^{-a}\tau(p)t.
\]
The coordinate ratios of $t$ belong to $\Q(\lambda)$. The eigenvalue on the right is consequently an
algebraic integer in this field, and positivity bounds all its conjugates. The same argument applies to both rows.
At each fixed level $n$, the trace of a minimal projection $p$ therefore takes only finitely
many values. Since the corresponding vertex has weight $\delta^n\tau(p)$, only finitely
many vertex weights occur at that level.

For (ii), construct the first two columns of the grid over the field generated by the
coefficients of the initial inclusions and their trace data. The ideal of algebraic-coefficient
relations among these data determines both rows up to semilinear isomorphism. Such an
isomorphism preserves the algebraic traces in \eqref{eq:weight} by Proposition~\ref{pr:trace}.
There are only countably many relation ideals.

With the cell data fixed, the space of weighted standard graph pairs is compact in the
topology of agreement on finite truncations, and its derived sets are empty after finitely
many steps. In particular the isolated pairs are dense in $\mathscr P_\infty$. Thus each
$P(n)$ has at least one isolated completion $Q$. Several such $Q$ may extend $P(n)$,
but for some $m\ge n$ only $Q$ extends $Q(m)$ in $\mathscr P_\infty$. One can take
$Q=P$ precisely when $P$ is isolated.

For general hyperfinite subfactors, a continuum of pairwise nonisomorphic amenable
standard invariants  already occur at index eight. This follows by applying the
group-type construction of Bisch and Haagerup \cite[\S4]{BH} to Grigorchuk's groups
of intermediate growth \cite[Theorem~7.2(1)]{Grig}. In particular, the set
$\mathscr G^a$ of amenable standard $\lambda$-lattices in a question stated in 
\cite[\S6.3.4]{WRep} is uncountable. Proposition~\ref{pr:eight} gives a different
proof in which the dimensions of the higher relative commutants distinguish the
members of the family. For one member this dimension sequence is noncomputable,
which excludes a presentation by a Markov cell. (Throughout this paper, amenability for extremal subfactors $N\subset M$ and  subfactor graphs $\Gamma_{N\subset M}$,  
respectively 
standard $\lambda$-lattices $\mathcal G$, is in the sense of Popa, as defined in  several equivalent ways in \cite{PopaAmen}, see also \cite{Pa}, \cite{WRep}, requiring for  
instance that $N, M$ be hyperfinite and $\|\Gamma_{N\subset M}\|^2=[M:N]$, respectively 
$\|\Gamma_{\mathcal G}\|^2=\lambda^{-1}$.)

In the last section, we generalize some of the previous results to the slightly more complicated case of
commuting squares whose corners are countable direct sums of full matrix algebras.
Fixing the inclusion graph $\Lambda$ of the left vertical inclusion
$A_{0,0}\subset A_{1,0}$ in the starting square gives only finitely many weighted
standard graph pairs through each prescribed level. If this vertical inclusion
graph $\Lambda$ contains arbitrarily long unbranched segments and the limit
subfactor $N\subset M$ is irreducible of index greater than four, then the principal
and dual principal graphs of $N\subset M$ are both $A_\infty$ and its standard
invariant is  TLJ{\renewcommand{\thefootnote}{\fnsymbol{footnote}}\footnote[1]{Notice that the fact that for every $\lambda^{-1}>4$ the lattice of inclusions given by the Jones projections is indeed a subfactor lattice (i.e., it is standard) is a well known result of Popa from \cite{Markov}.}} (abbreviated for Temperley-Lieb-Jones), see Theorem~\ref{th:detect-ainfty}.

Section~\ref{sec:arith} gives the trace estimate and its consequences for integral
and intermediate indices. Section~\ref{sec:global} treats countability, local limits
and specialization. Section~\ref{sec:examples} gives examples arising from
Markov cells and compares them with general hyperfinite inclusions. In
Section~\ref{sec:diagrams} we study the embeddings between the two rows of the
standard invariant. Section~\ref{sec:countable} treats the countable multi-matrix case.
The appendix gives a family with a fixed weighted standard graph pair in which
the embeddings between the two rows have infinitely many types at one finite level.

\medskip

\noindent\textbf{AI Statement.} We initiated this project  in 2003-2004, when we tried unsuccessfully to prove the finiteness result in 
part $(i)$ of Theorem 1.1. Upon revisiting that approach with the help of
OpenAI's ChatGPT, we were able to finalize the proof.  ChatGPT also assisted with the development and exposition of the
other results in this paper and their proofs,  and with checking references. The authors take full responsibility
for the entire mathematical content of the paper.


\section{Traces in the higher relative commutants}\label{sec:arith}

Extend \eqref{eq:square} by the basic construction in both directions to obtain the grid
$(A_{i,j})_{i,j\geq0}$. Its horizontal limits $A_{i,\infty}=(\bigcup_j A_{i,j})''$ are the
algebras $M_{i-1}$ of the Jones tower. Ocneanu's compactness theorem gives
\begin{equation}\label{eq:compact}
 \PP_{r,+}=A_{0,1}'\cap A_{r,0},\qquad
 \PP_{r,-}=A_{1,1}'\cap A_{r+1,0}.
\end{equation}
Here the commutants are taken in $A_{r,1}$ and $A_{r+1,1}$, respectively. For the first
equality, compactness places $N'\cap M_{r-1}$ in $A_{r,0}$. Conversely, the horizontal Jones
projections commute with $A_{r,0}$ and, together with $A_{0,1}$, generate the bottom row.
Shifting the starting row gives the second equality. The identifications take place inside the grid and preserve the
inclusions and vertical Jones projections.

\begin{lemma}\label{lem:scalar}
For $x\in\PP_{r,+}$ one has $E_{A_{0,0}}(x)=\tau(x)1$. For $x\in\PP_{r,-}$ one has $E_{A_{1,0}}(x)=\tau(x)1$.
\end{lemma}
\begin{proof}
If $x\in A_{r,0}$, the rectangular commuting squares give $E_{A_{0,j}}(x)=E_{A_{0,0}}(x)$ for
all $j$. Passing to the limit gives $E_N(x)=E_{A_{0,0}}(x)$. For $x\in N'\cap M_{r-1}$,
bimodularity puts $E_N(x)$ in $Z(N)=\C1$. Trace preservation gives the asserted value. The same
argument starting at row one applies to $M$.
\end{proof}

For projections in the relative commutant of an inclusion of factors, the scalar expectation in
the proof is the observation relating their traces to the relative dimension set in
\cite[Proposition~1.4]{RelDim}. In the present setting the grid permits us to compute that
scalar in the finite algebra $A_{r,0}$.

Write $t=(t_i)_i$ for the traces of minimal projections in the simple summands of $A_{0,0}$.
Let $B$ be the inclusion matrix of $A_{0,0}\subset A_{1,0}$, with rows indexed by these summands. The successive inclusion matrices in the first column
are $B,B^t,B,\ldots$. At height $2a$ the summands have the same labels as at height zero, and
the minimal trace vector is $\lambda^at$, by the Markov property. Restriction of the trace from
height two to height zero gives
\begin{equation}\label{eq:PF}
                            (BB^t)t=\lambda^{-1}t.
\end{equation}
Since the inclusion graph is connected, the positive eigenvector is unique up to scale.
Normalizing one coordinate to one and solving \eqref{eq:PF} over $K=\Q(\lambda)$ gives $t_i/t_j\in K$
for all $i,j$. The same assertion at height one uses $B^tB$.

\begin{proposition}\label{pr:trace}
Let $p$ be a projection in either $\PP_{n,+}$ or $\PP_{n,-}$ and let $a=\lceil n/2\rceil$. Then
$x=\lambda^{-a}\tau(p)$ is an algebraic integer in $\Q(\lambda)$, and
\[
                 |\sigma(x)|\leq x\leq \lambda^{-a}
                 \qquad(\sigma:\Q(\lambda)\hookrightarrow\C).
\]
In particular the possible values of $\tau(p)$ lie in a finite set depending only on $\lambda^{-1}$ and $n$.
\end{proposition}
\begin{proof}
By inclusion in the same row we may work in degree $2a$. Consider the first row, and write
$A_{0,0}=\bigoplus_i M_{b_i}(\C)$. In the $j$th block at height $2a$, this algebra acts on
$\bigoplus_i\C^{b_i}\otimes V_{ij}$ by its defining representations. Since $p$ commutes with
$A_{0,0}$, its component in this block is $\bigoplus_i1_{b_i}\otimes p_{ij}$. Set
$T_{ij}=\operatorname{rank}p_{ij}$. If $f_i$ is a minimal projection in the $i$th initial
summand, the two evaluations of $\tau(f_i p)$ give
\begin{equation}\label{eq:ranks}
        t_i\tau(p)=\lambda^a\sum_jT_{ij}t_j,\qquad Tt=xt.
\end{equation}
The first identity uses Lemma~\ref{lem:scalar} and the minimal trace vector at height $2a$.
Since $t_j/t_i\in K$, it gives $x\in K$. The matrix $T$ has integer entries, so $x$ is
integral. For $D_t=\operatorname{diag}(t_i)$ the nonnegative matrix $D_t^{-1}TD_t$
has row sums $x$. Hence $\rho(T)=x$, and every conjugate of $x$ is an eigenvalue of $T$.

Starting at $A_{1,0}$ gives the same bound in the second row. The minimal polynomial of
$x$ has degree at most $[K:\Q]$ and all its roots have absolute value at most
$\lambda^{-a}$. Its integer coefficients therefore have only finitely many possible values.
\end{proof}

In independent work carried out in parallel, in \cite{BN2} even more precise results about this range of traces are obtained.

\begin{proof}[Proof of Theorem~\ref{th:main}\textup{(i)}]
By Proposition~\ref{pr:trace}, the positive minimal traces in both rows through degree $n$
belong to a finite set with least element $c>0$. In a row algebra with block sizes $b_i$
and minimal traces $s_i$,
\[
                 1=\sum_i b_i s_i\ \geq\ c\sum_i b_i .
\]
Thus there are finitely many traced block lists and inclusion matrices. The basic construction identifies each vertex
at level $j$ with its reflected copy at level $j+2$ \cite[Corollary~1.7]{Axiomat}.
There are only finitely many possible matchings of the block labels. This gives finitely many rooted truncations on
each side, with weights $\delta^j s_i$ at level $j$. Applying the result at $n+1$ also
gives finitely many one-step extensions at fixed index.
\end{proof}

\begin{corollary}\label{cor:weights}
For fixed index $\lambda^{-1}\in\mathcal J$ and $D>0$ the weights $d(v)\leq D$ belong to a finite set, independently of the
distance of $v$ from the root and of the presenting Markov cell.
\end{corollary}
\begin{proof}
An even irreducible summand $Z$ has $d(Z)\in K$ integral with $|\sigma(d(Z))|\leq d(Z)$, by
\eqref{eq:ranks}. For an odd summand $Y$, Proposition~\ref{pr:trace} gives $\delta\,d(Y)\in K$.
Decomposing $Y\overline Y$ into even irreducibles expresses $d(Y)^2$ as a sum of their
dimensions, with nonnegative integral multiplicities. Hence $d(Y)^2$ is integral and every
conjugate has absolute value at most $d(Y)^2$. It follows that $d(Y)$ is an algebraic integer in
$\Q(\delta)$ and all its conjugates have absolute value at most $d(Y)$. In this fixed number
field the minimal-polynomial argument of Proposition~\ref{pr:trace} applies with bound $D$.
\end{proof}

\subsection{Intermediate subfactors and integral index}

\begin{corollary}\label{cor:inter}
Let $N\subset M$ arise from a Markov cell as in Theorem~\ref{th:main},
with index $[M:N]=\lambda^{-1}\in\mathcal J$. For every intermediate subfactor $N\subset L\subset M$,
both $[L:N]$ and $[M:L]$ are algebraic integers in $\Q([M:N])$. For fixed
$[M:N]$, only finitely many ordered pairs $([L:N],[M:L])$ occur.
If $[M:N]$ is an integer, both indices divide $[M:N]$.
\end{corollary}
\begin{proof}
The orthogonal projection $e_L$ of $L^2(M)$ onto $L^2(L)$ belongs to
$N'\cap M_1$, and $\tau(e_L)=[M:L]^{-1}$ \cite{Bi}. Thus
$[M:N]\tau(e_L)=[L:N]$. In the dual inclusion $M\subset M_1$, the intermediate
factor $\langle M,e_L\rangle$ has index $[M:L]$ over $M$. Apply
Proposition~\ref{pr:trace} in degree two to these two intermediate
projections. This gives algebraic integrality and the finite set of values
for each index. When $[M:N]\in\Z$, a rational algebraic integer is an integer
and $[M:L][L:N]=[M:N]$.
\end{proof}

For finite-depth subfactors of integral index this divisibility is due to
Bisch \cite[Theorem~3.2]{BiRat}. The field assertion also follows from the grid factorization
of Bisch and C\'aceres \cite[Theorem~6.3 and Lemma~6.4]{BCinter}. Let $B_L$ be the first
vertical inclusion matrix for $N\subset L$ and let $t,t'$ be its lower and upper minimal
trace vectors. Then
\[
 t=B_Lt',\qquad B_L^tB_Lt'=[L:N]t',\qquad B_LB_L^tt=[L:N]t.
\]
Since $t_i/t_j\in\Q([M:N])$ by \eqref{eq:PF}, the last identity gives $[L:N]\in\Q([M:N])$ and
hence $[M:L]=[M:N]/[L:N]\in\Q([M:N])$. Both indices are squared norms of integral inclusion
matrices. For $[M:N]=14$ the only possible pairs for a proper intermediate subfactor are
$([L:N],[M:L])=(2,7)$ and $(7,2)$.

\begin{theorem}\label{th:integer}
Let $N\subset M$ arise from a Markov cell of integral index $[M:N]=sh^2$,
where $s$ is squarefree and $h$ is a positive integer. On either graph, the
dimensions at even vertices are integers and the dimensions at odd vertices
belong to $\sqrt{s}\,\Z$. If $n=2r+\epsilon$, $\epsilon\in\{0,1\}$,
then for every projection $p\in\PP_{n,\pm}$,
\[
                 \tau(p)\in ([M:N]^rh^\epsilon)^{-1}\Z\cap[0,1].
\]
Moreover $\dim_\C(N'\cap M)\le h^2$. For every positive integer there exists
a Markov cell whose subfactor has that index, attains the dimension bound, and realizes
every listed trace in every degree on both sides. In particular, squarefree
index implies irreducibility, and prime index also implies maximality.
\end{theorem}
\begin{proof}
For an even vertex $v$, \eqref{eq:weight} and Proposition~\ref{pr:trace}
give $d(v)\in\Z$. For an odd irreducible bimodule $Y$ they give
$m=\sqrt{[M:N]}\,d(Y)\in\Z$. The even bimodule $Y\overline Y$ is a sum of
irreducibles of integral dimension, whence $m^2/[M:N]=d(Y)^2\in\Z$.
Thus $h\mid m$ and $s\mid (m/h)^2$. Since $s$ is squarefree,
$sh\mid m$, proving $d(Y)\in\sqrt{s}\,\Z$. Dividing the vertex
dimensions by $[M:N]^{n/2}$ gives the asserted traces of minimal projections.
Additivity gives the claim for arbitrary projections.

Write $N'\cap M=\bigoplus_i M_{b_i}(\C)$. The minimal trace in its $i$th
summand has the form $k_i/h$, $k_i\in\Z_{>0}$. Hence
$\sum_i b_i k_i=h$ and $\sum_i b_i^2\le h^2$. If $h=1$ this
commutant is scalar. The assertion on maximality follows from
Corollary~\ref{cor:inter}.

For sharpness take the tensor product of a cyclic group subfactor of order $s$ and
$R\otimes1\subset R\,\overline\otimes\,M_h(\C)$, omitting the cyclic factor when $s=1$.
For $s>1$, let $V=\ell^2(C_s)$ carry the regular representation of $C_s=\Z/s\Z$. Put
$D_0=\C$ and $D_j=\End(V\otimes\bar V\otimes\cdots)$ with $j$ alternating factors.
Conjugation gives the vertical inclusions
\[
 D_j\ \subset\ D_j\rtimes C_s
       \ \cong\ \bigoplus_{\chi\in\widehat{C_s}} M_{s^j}(\C).
\]
Equivariance of the partial trace gives the commuting-square relation. The group
unitaries already lie in $D_j\rtimes C_s$, so $D_{j+1}(D_j\rtimes C_s)$ spans
$D_{j+1}\rtimes C_s$.

The lower horizontal multiplicity is $s$ and every vertical multiplicity is one.
Tensoring any character with the regular representation gives every character once,
so every upper horizontal multiplicity is one. These inclusions are connected and Markov
for the normalized traces. The projection onto the normalized identity vector on two
successive legs is $C_s$-invariant and implements partial trace on each crossed-product
coefficient. Transposing the upper inclusion matrix gives the next block sizes,
so this Jones projection generates the next basic construction.

A nonidentity $g\in C_s$ moves a rank-one diagonal projection on every odd tensor leg.
These projections form a central sequence, so the limit action is outer. The row limits
give $R\subset R\rtimes C_s$. The two even systems are indexed by $C_s$ and $\widehat{C_s}$,
with weights one. Each graph has a single odd vertex of weight $\sqrt{s}$.

For the matrix factor use the Markov cell with rows $\C\subset M_2(\C)$ and
$M_h(\C)\otimes1\subset M_h(\C)\otimes M_2(\C)$ and the natural vertical maps.
Its generating bimodule is the sum of $h$ copies of a Morita equivalence. Its only
simple object in each parity has weight one. Thus in the product every minimal projection
at level $2r+\epsilon$ has trace
\[
 \frac{(\sqrt{s})^\epsilon}{[M:N]^{r+\epsilon/2}}
   =\frac{1}{[M:N]^r h^\epsilon}.
\]
Orthogonal sums realize every listed trace, and $N'\cap M\cong M_h(\C)$.
\end{proof}

When $h\ge2$, the full list of traces can also be attained at infinite
depth. Keep the two rows of the matrix Markov cell in the last proof and take
as right vertical map
\[
       y\longmapsto \sum_{j=1}^h e_{jj}\otimes U_j y U_j^*,\qquad
       U_2=\operatorname{diag}(1,z),\quad U_j=1\ (j\ne2),
\]
where $z\in\T$ has infinite order. Partial trace gives the commuting-square relation,
and multiplication by the matrix units of $M_h(\C)$ gives nondegeneracy. The successive
tensor legs carry $\operatorname{Ad}U_j$ and $\operatorname{Ad}\overline{U_j}$, so their
tensor product fixes the Jones projection. Writing $\alpha_j$ for the resulting
automorphism of $R$, the row limits give Popa's diagonal inclusion \cite[\S5.1.5]{Pa},
\[
 R\longrightarrow M_h(R),\qquad x\longmapsto\sum_j e_{jj}\otimes\alpha_j(x).
\]
Under Morita equivalence all its simple bimodules are automorphism bimodules of
dimension one. Since $\alpha_1=\mathrm{id}$, every power of $[\alpha_2]$ occurs on the
even side. For $k\ne0$, $\alpha_2^k$ multiplies $e_{21}$ on each odd leg by $z^k\ne1$.
These matrix units form a central sequence, so every such power is outer. This gives
infinite depth, and tensoring with the cyclic factor gives the same trace list at index
$sh^2$.

\begin{corollary}\label{cor:endpoint}
Assume $[M:N]$ is an integer and let $\Delta$ be either the principal graph or the dual
principal graph. If $r\ge1$ and $\Delta(2r)$ is a simple path of length $2r$, then every
vertex at distance $2r+1$ from the root has a neighbor at distance $2r+2$.
\end{corollary}
\begin{proof}
Let $v$ be the vertex at distance $2r$. Along the initial path,
\[
 d_0=1,\qquad d_1=\sqrt{[M:N]},\qquad d_{j+1}=\sqrt{[M:N]}\,d_j-d_{j-1}\quad(1\le j<2r).
\]
Hence $a=d(v)=U_{2r}(\sqrt{[M:N]}/2)$, where $U_j$ is the Chebyshev polynomial of the second
kind. This is an integer polynomial in $[M:N]$ with constant term $(-1)^r$, so $\gcd(a,[M:N])=1$.

If $w$ at distance $2r+1$ has no successor, all its edges end at $v$. Let $m>0$ be their
multiplicity. Then $\sqrt{[M:N]}\,d(w)=ma$ and $d(w)^2\in\Z$ by Theorem~\ref{th:integer}.
Thus $[M:N]\mid m^2$. But $v$ has an edge to its predecessor as well, so \eqref{eq:degree}
gives $m^2+1\le [M:N]$, a contradiction.
\end{proof}

For comparison, in a fusion ring multiplicatively generated by an object
$X$, the Frobenius--Perron dimensions of the simple objects belong to
$\Q(\operatorname{FPdim}(X))$ \cite[Proposition~1.7]{GS}.

\section{Countability of weighted standard graph pairs}\label{sec:global}

\subsection{The field of definition}
Choose matrix units, with ordered summands, for the four algebras in \eqref{eq:square}. Let
$\mathbf c=(c_1,\ldots,c_s)$ consist of the coefficients of the four inclusion maps, the minimal
traces and the two Markov scalars, in a fixed order. Put $\F=\{z\in\C:z\text{ is algebraic over
}\Q\}$ and $k=\F(\mathbf c)$. We first regard the initial diagram as a diagram of algebras with
a linear trace. In particular all four algebras are split matrix algebras over $k$ after the
matrix units have been specified.

\begin{lemma}\label{lem:field}
The first two columns of the grid, their traces and Jones projections, and the two rows in
\eqref{eq:compact} are defined over $k$. These models are carried to one another by any field
isomorphism carrying the marked coefficients of one Markov cell to those of another.
\end{lemma}
\begin{proof}
For a column inclusion $U\subset V$, the expectation is the unique solution of
\[
             \tau(aE_U(x))=\tau(ax)\qquad(a\in U).
\]
The trace pairing on $U$ is nondegenerate over $\C$, hence over $k$, so $E_U$ is defined
over $k$. Represent $V$ by left multiplication on itself and put $e(x)=E_U(x)$. The
basic construction and its trace are given by
\[
 \langle V,e\rangle=\operatorname{span}_k VeV,\qquad
 eze=E_U(z)e,\qquad \tau(xey)=\lambda\tau(yx)\quad(x,y,z\in V).
\]
The horizontal inclusion sends $xey$ to the product of the images of $x,y$ with the
common Jones projection between them. Induction therefore constructs both columns over $k$.

For each commutant in \eqref{eq:compact}, impose $[x,a]=0$ on a basis of $A_{0,1}$ or
$A_{1,1}$. The kernel commutes with field extension, and the inclusions and Jones
projections are inherited from the grid. Every construction respects the marked
coefficients.
\end{proof}

\begin{proposition}\label{pr:relations}
For fixed ordered block sizes, the prime ideal
\begin{equation}\label{eq:ideal}
 \mathfrak p_{\mathbf c}=\{f\in\F[X_1,\ldots,X_s]:f(\mathbf c)=0\}
\end{equation}
determines the full weighted standard graph pair $(\Gamma,\Gamma')$.
\end{proposition}
\begin{proof}
If $\mathfrak p_{\mathbf c}=\mathfrak p_{\mathbf c'}=\mathfrak p$, evaluation identifies
both coefficient fields with $\operatorname{Frac}(\F[\mathbf X]/\mathfrak p)$. The resulting
isomorphism extends to $\sigma\in\operatorname{Aut}(\C/\F)$, by matching
transcendence bases of $\C$ over the two fields and extending across algebraic closures.
The bases have the same cardinality since both fields are countable.

By Lemma~\ref{lem:field}, $\sigma$ induces semilinear isomorphisms of the rows preserving
the inclusions and Jones projections. They carry central blocks to central blocks and
preserve ranks of idempotents. Thus they preserve both the inclusion multiplicities
and the reflected blocks determined by the basic construction.

A primitive idempotent is similar to a minimal orthogonal projection in its block. Its
trace, algebraic by Proposition~\ref{pr:trace}, is therefore fixed by $\sigma$.
Since $\delta\in\F$, \eqref{eq:weight} gives the same vertex weights in every degree.
\end{proof}

\begin{proof}[Proof of Theorem~\ref{th:main}\textup{(ii)}]
There are countably many ordered block lists. For each list, $\F[\mathbf X]$ is countable
and every ideal is finitely generated, so there are only countably many ideals.
By Proposition~\ref{pr:relations}, each relation ideal that occurs determines a single
weighted standard graph pair.
\end{proof}

Fix a height and a pair of labeled weighted row diagrams through that height. In the
linear systems of Lemma~\ref{lem:field}, stratify by the nonzero pivot minors. On each
stratum the row operations, inclusions, traces and Jones projections have coefficients
rational in $\mathbf c$.

At each level introduce a matrix-unit basis $u^\alpha_{ij}$, with $\alpha$ running over
the proposed blocks. For an inclusion $\iota$ to the next level, let $z_\beta$ be the
central identity of the target block $\beta$. A minimal trace $s_\alpha$ and an inclusion
multiplicity $m_{\alpha\beta}$ are prescribed by
\[
 \tau(u^\alpha_{11})=s_\alpha,\qquad
 \operatorname{rank}_{\beta}\!\big(z_\beta\iota(u^\alpha_{11})\big)=m_{\alpha\beta}.
\]
Here the rank is taken in the target matrix units. Impose their multiplication relations
and a nonzero basis determinant. Two levels later the same rank test on $u^\alpha_{11}e$,
with $e$ the Jones projection, identifies the reflected block. By the proof of
Proposition~\ref{pr:relations}, algebraic matrix units suffice.

The rank conditions are given by minors. Clearing the pivot denominators and eliminating
the matrix-unit variables by Chevalley's theorem \cite{Chev} gives a constructible set
over $\F$, that is, a finite Boolean combination of polynomial equalities. On Markov cells it describes exactly the prescribed diagram. For a weighted truncation
take the finite union over its compatible labeled diagrams, using \eqref{eq:weight} for
the minimal traces at the fixed index.

\begin{corollary}\label{cor:compute}
Given the ordered block sizes and generators for $\mathfrak p_{\mathbf c}$, there is an
algorithm which returns $(\Gamma(n),\Gamma'(n))$ and their vertex dimensions for any $n$. In particular
the rooted closed-walk counts are computable on both the principal and the dual principal graph.
\end{corollary}
\begin{proof}
Represent algebraic numbers by their polynomials and isolating regions. Gr\"obner basis ideal
membership gives arithmetic and equality in the fraction field of $\F[\mathbf X]/\mathfrak
p_{\mathbf c}$ \cite{CLO}. Thus one can carry out Lemma~\ref{lem:field} through the prescribed
degree. In particular $\dim\PP_{n,\pm}$, the number of rooted closed walks of length $2n$ on the
corresponding graph, is computable.

For the diagrams, enumerate the block sizes, inclusion matrices, reflected block labels and
algebraic minimal traces. Test the preceding matrix-unit conditions over an algebraic closure of
the coefficient field. Replacing $f\ne0$ by $fy=1$ and testing properness of the resulting ideal
decides existence by the Nullstellensatz. The test has the same answer after extension to $\C$.
Actual matrix units with algebraic minimal traces exist, so the search terminates. The algorithm
takes generators of the exact relation ideal as input.
\end{proof}

\subsection{Limits of weighted standard graph pairs}
Fix the data of a Markov cell and write $\mathscr P$ for the space of isomorphism classes of full weighted
standard graph pairs realized by cells with these data. A basic neighborhood of $P$ consists
of the pairs $Q$ for which $Q(n)\simeq P(n)$ at a prescribed step $n$. Write $Y'$ for the nonisolated points of a space $Y$, $Y^{(0)}=Y$, and
$Y^{(j+1)}=(Y^{(j)})'$.

\begin{theorem}\label{th:topology}
The space $\mathscr P$ is compact and $\mathscr P^{(j)}=\varnothing$ for some finite $j$. Its
subspace $\mathscr P_\infty$ of infinite-depth pairs is closed and
$\mathscr P_\infty^{(j)}=\varnothing$ for the same $j$. Every nonempty open subset
of $\mathscr P_\infty$ contains at least one point isolated in $\mathscr P_\infty$.
\end{theorem}
\begin{proof}
Write $k_0=\F\cap\mathbb R$. In real and imaginary coordinates the tuples defining the fixed
cell data form a semialgebraic set $X\subset\mathbb R^l$ over $k_0$. Indeed the trace weights
of a connected Markov inclusion are algebraic by \eqref{eq:PF} and normalization. The unital
$*$-homomorphism relations, the commuting-square condition, the trace identities and the prescribed
multiplicities are given by polynomial equations and rank tests. Nondegeneracy is the full-rank
condition on the span of products. Whether the horizontal towers have $\mathrm{II}_1$ factor
limits is fixed by their inclusion matrices.

Put $D=k_0[X_1,\ldots,X_l]$. For $b\in X$ let $p_b$ be the ideal of real algebraic-coefficient
polynomials vanishing at $b$, and let $\mathcal K=\{p_b:b\in X\}$. Identify ideals with their
characteristic functions in $\{0,1\}^{D}$. This ambient space is compact and metrizable. We
claim that $\mathcal K$ is closed. Suppose $p_{b_i}\to p$. The ideal and primality conditions
involve only finite membership tests, so $p$ is a proper prime ideal. A finite generating set
for $p$ shows that eventually $b_i\in Y=X\cap V(p)$. Every $f\notin p$ is eventually nonzero at
$b_i$. Hence the ideal of polynomials in $D$ vanishing on $Y$ is exactly $p$.

Partition $Y$ into finitely many connected real analytic semialgebraic manifolds \cite{BCR}. One
of them, say $S$, has vanishing ideal $p$. Otherwise choose for each manifold a polynomial
outside $p$ that vanishes on it. Their product vanishes on $Y$ and hence is in $p$, contrary to
primality. For every $f\notin p$ the zero set of $f$ on $S$ is closed with empty interior, by
analytic continuation. There are countably many such polynomials, so the Baire theorem gives
$b\in S$ with $p_b=p$. This proves the claim.

We claim that
\[
 \mathcal K^{(j)}\subseteq\{p:\dim(D/p)\ge j\},\qquad
 \mathcal K^{(l+1)}=\varnothing .
\]
The first inclusion is immediate at $j=0$. If $\dim(D/p)=j$, requiring membership of
a finite generating set for $p$ gives the neighborhood $\{q\in\mathcal K:q\supseteq p\}$.
Every strict prime overideal has smaller quotient dimension. By induction this neighborhood
isolates $p$ in $\mathcal K^{(j)}$ whenever $p$ belongs to that set. The second assertion
follows from $\dim D=l$.

Proposition~\ref{pr:relations} defines a surjection $\pi:\mathcal K\to\mathscr P$ by taking
real and imaginary parts of the relations. A finite truncation is determined by finitely many
membership tests in $p_b$, so $\pi$ is continuous. The truncation spaces are finite and
discrete by Theorem~\ref{th:main}\textup{(i)}. Their product separates full pairs, since
the rooted isomorphisms at successive steps form a finitely branching tree.
Thus $\mathscr P$ is compact and metrizable.

For a continuous surjection $f:E\to F$ of compact metric spaces, $F'\subset f(E')$.
Indeed, lift a sequence of distinct points converging to $y\in F'$ and take a convergent
subsequence of the lifts. Iterating gives $\mathscr P^{(j)}\subseteq\pi(\mathcal K^{(j)})$.
A finite-depth pair is isolated at any step exceeding the root radii of both graphs.
Thus $\mathscr P_\infty$ is closed and its derived sets satisfy the same bound.

Let $U\subseteq\mathscr P_\infty$ be nonempty and open. Choose $Q\in U$ of least rank $r$,
where rank $r$ means membership in $\mathscr P_\infty^{(r)}\setminus\mathscr P_\infty^{(r+1)}$.
Then $U\subseteq\mathscr P_\infty^{(r)}$. Since $Q$ is isolated in that derived set,
it is isolated in $U$ and hence in $\mathscr P_\infty$.
\end{proof}

\begin{proof}[Proof of Theorem~\ref{th:main}\textup{(iii)}]
Write $U_j(P)=\{S\in\mathscr P_\infty:S(j)\simeq P(j)\}$. By
Theorem~\ref{th:topology}, $U_n(P)$ contains an isolated pair $Q$.
The sets $U_m(Q)$, $m\ge n$, form a neighborhood basis at $Q$, so for some $m\ge n$,
\[
                  Q\in U_n(P),\qquad U_m(Q)=\{Q\}.
\]
These are precisely the two assertions in \textup{(iii)}.
\end{proof}

One can also ask for isolation among all cells with a prescribed root graph.
More precisely, let $\mathscr P_{\Lambda,\infty}$ consist of the weighted
standard graph pairs, up to isomorphism, of infinite-depth subfactors arising
from cells in $\mathscr C_\Lambda$. For each $P\in\mathscr P_{\Lambda,\infty}$
and $n\ge0$, does there exist $Q\in\mathscr P_{\Lambda,\infty}$ with
$Q(n)\simeq P(n)$ such that some $Q(m)$, $m\ge n$, determines $Q$ uniquely in
$\mathscr P_{\Lambda,\infty}$? Theorem~\ref{th:topology} gives isolation
within a family with prescribed cell data. It leaves this question open when
the other inclusion matrices and the corner algebras are allowed to vary.

There is a corresponding approximation assertion for Markov cells. Each nonempty truncation fiber
in $X$ is semialgebraic over the real closed field $k_0$. Its intersection with any rational
open ball meeting that fiber has a $k_0$-point by real closed field transfer \cite{BCR}. Thus
any given Markov cell can be approximated in the matrix-unit coordinates by Markov cells with algebraic
coefficients and the same prescribed truncation. In particular a pair isolated in the full space
$\mathscr P$ has a presentation over $\F$.

\subsection{Specialization}
Suppose the coefficients of the four inclusions and their trace data are rational functions of
$z=(z_1,\ldots,z_r)$ over $\F$, with the ordered inclusion matrices fixed. Call a parameter
admissible if the functions are regular there and define a Markov cell as in \eqref{eq:square}.

\begin{corollary}\label{cor:spec}
All admissible tuples algebraically independent over $\F$ give the same full weighted
standard graph pair. If $r=1$ and there is an admissible transcendental parameter, then for every integer $n\ge0$ there
exists a finite set $E_n$ of algebraic numbers such that every admissible parameter
outside $E_n$ gives its weighted truncation at step $n$.
\end{corollary}
\begin{proof}
Evaluation at algebraically independent coordinates embeds $\F(z_1,\ldots,z_r)$ in $\C$. The two
evaluated lists have the same ideal of relations, so Proposition~\ref{pr:relations} applies. For
$r=1$, pull the constructible truncation test back to the affine line on the domain of the
rational functions. A constructible subset of the line over $\F$ containing a transcendental
point is cofinite, and every point in its complement is algebraic.
\end{proof}

Suppose in addition that the two columns have fixed models over $\F(z_1,\ldots,z_r)$
in every degree, with commutator matrices in \eqref{eq:compact} regular at an admissible
$z_0$. Assume the Jones projections generate both rows at $z_0$. Let $J_{n,\pm}$ be
the algebra they generate with the identity in degree $n$. Its traced dimension is fixed
by the index. At each admissible algebraically independent tuple $z$, the commutator rank
is at least its value at $z_0$, by the nonvanishing-minor criterion. Thus
\[
 \dim J_{n,\pm}\le\dim\PP_{n,\pm}(z)\le\dim\PP_{n,\pm}(z_0)=\dim J_{n,\pm}.
\]
The Jones projections therefore generate both rows at $z$ in every degree, giving the
TLJ standard invariant.

\section{Examples and limitations}\label{sec:examples}

\subsection{Infinitely many principal graphs with the same Markov cell data}

\begin{lemma}\label{lem:product}
For the tensor product of two Markov cells, the row limit is the
tensor product of the two inclusions. In the principal graph and in the dual principal graph, each edge
consists of a simultaneous edge step in the two factors, with weights
multiplied. The distance of a pair from the root is the larger of the distances
of its two vertices from their respective roots.
\end{lemma}
\begin{proof}
At each step the tensor product of the Jones projections
implements the product expectation. Since the span of the products $xey$ is
the next algebra in the basic construction, the two row limits give the
inclusion $N_1\overline\otimes N_2\subset M_1\overline\otimes M_2$.
The same argument in the tower of factors gives, on either side,
\begin{equation}\label{eq:product-rows}
 \PP_{n,\pm}=\PP^{(1)}_{n,\pm}\otimes\PP^{(2)}_{n,\pm}.
\end{equation}
By \eqref{eq:product-rows}, the vertices are pairs $(v_1,v_2)$ of matching parity.
Their weights and the edge multiplicities are
\[
 d(v_1,v_2)=d_1(v_1)d_2(v_2),\qquad
 m_{(v_1,v_2),(w_1,w_2)}=m^{(1)}_{v_1w_1}m^{(2)}_{v_2w_2}.
\]
Indeed, the simple summands are exterior tensor products of the summands in the two
factors. A path to the nearer vertex can be extended by backtracking in pairs of steps.
The distance to $(v_1,v_2)$ is therefore the larger of the two distances, and the
factor truncations at step $n$ determine the product truncation at that step.
\end{proof}

Our Markov cell realizations of Popa's index-four examples already give infinitely
many distinct principal graphs $D_{L+2}^{(1)}$, $L\ge2$, with the same four
corner algebras, inclusion matrices and trace. We tensor with the fixed
$D_\infty$ example to obtain subfactors that all have infinite depth and
still have pairwise nonisomorphic principal graphs.

\begin{proposition}\label{pr:many}
There are Markov cells $\mathcal C_2,\mathcal C_3,\ldots,\mathcal C_\infty$
with the same four corner algebras, inclusion matrices and trace, whose
subfactors are irreducible of index $16$ and infinite depth. Their principal and dual
principal graphs are amenable, and the principal graphs are pairwise nonisomorphic.
If $P_L$ denotes the weighted standard
graph pair of $\mathcal C_L$, then for each finite $L\ge2$,
\[
 P_L(n)\simeq P_\infty(n)\quad(0\le n<L).
\]
The principal graphs of $\mathcal C_L$ and $\mathcal C_\infty$ first differ
at level $L$. In particular, $P_L$ converges to $P_\infty$.
\end{proposition}

\begin{proof}
We use the index-four inclusions $R^H\subset R\rtimes K$ studied by Popa
in \cite{PopaGroups} and \cite[\S5.2, pp.~231--232]{Pa}, where
$H$ and $K$ are generated by two outer involutions of $R$.
If their product has order $L\ge2$ in $\operatorname{Out}(R)$, they
generate a dihedral group there. Write $\Gamma_L$ for the principal graph.
Popa's description and the classification of Izumi and Kawahigashi
\cite{IK} give
\[
 \Gamma_L=D_{L+2}^{(1)}\quad(2\le L<\infty),\qquad
 \Gamma_\infty=D_\infty
\]
for finite and infinite order, respectively. For finite $L$ there are $L$
isomorphism classes with graph $D_{L+2}^{(1)}$. We use the class with
trivial obstruction in $H^3(G_L,\T)$, where $G_L$ is the dihedral group
generated by the two involutions. We first realize these inclusions by
Markov cells with common data, and then tensor each one with the
infinite-order example.

\smallskip\noindent\emph{Markov cells for the index-four inclusions.}
Take $V=\C^2$. For $u\in\T$ with $u^2\ne1$, put
\[
 h=\begin{pmatrix}0&1\\1&0\end{pmatrix},\qquad
 k_u=\begin{pmatrix}0&\bar u\\u&0\end{pmatrix},\qquad
 k_u h=\operatorname{diag}(\bar u,u).
\]
The projective classes of $h$ and $k_u$ generate $G_L$ with
$L=\operatorname{ord}(u^2)$, since $(k_u h)^j$ is scalar precisely when
$u^{2j}=1$. Let $H=\langle[h]\rangle$ and $K=\langle[k_u]\rangle$.
On $B_j=\End(V\otimes\bar V\otimes\cdots)$, with $j$ alternating legs,
let $G_L$ act by conjugation using $g$ on $V$ and $\bar g$ on $\bar V$.
These actions are compatible with $x\mapsto x\otimes1$ and give a genuine
action of $G_L$ on the tracial limit $R=(\bigcup_j B_j)''$. It is outer because
each nonidentity projective class moves some $x\in\End(V)$, and the
copies of $x$ on successive odd legs form a central sequence moved by a
fixed positive $2$-norm. Thus the product of the involutions has outer
order $L$, and the obstruction class is trivial.

Consider the first two columns ($j=1,2$) of
$B_j^H\subset B_j\rtimes K$. With $M_d=M_d(\C)$,
$D=\{h\}'\cap M_2$ and $E=\{h\otimes h\}'\cap M_4$, they are
\[
 \mathcal S(u)=
 \begin{array}{ccc}
 M_2\oplus M_2&\xrightarrow{\ j_u\ }&M_4\oplus M_4\\
 \big\uparrow{\scriptstyle\Delta}&&\big\uparrow{\scriptstyle\Delta}\\
 D&\xrightarrow{\ \iota\ }&E .
 \end{array}
 \qquad \iota(x)=x\otimes1_2,\quad \Delta(x)=(x,x).
\]
The two crossed-product blocks correspond to the two signs of the implementer.
On the second leg $\bar k_u$ has spectral projections $p_+(u),p_-(u)$, so
\[
 \begin{aligned}
 p_\pm(u)&=\tfrac12\begin{pmatrix}1&\pm u\\ \pm\bar u&1\end{pmatrix},\\
 j_u(a,b)&=\big(a\otimes p_+(u)+b\otimes p_-(u),\,
                 a\otimes p_-(u)+b\otimes p_+(u)\big).
 \end{aligned}
\]
Only $j_u$ depends on $u$. Each eigenspace of $h\otimes h$ contains
one copy of each first-leg sign. Both $p_+(u)$ and $p_-(u)$ have rank
one. Hence all four inclusion matrices are the $2\times2$ all-ones
matrix, and the upper-right trace is the average of the two normalized
matrix traces.

For completeness, the trace-preserving horizontal expectations on
$B_{j+1}^H$ and $B_{j+1}\rtimes K$ are partial trace on the last leg,
applied coefficientwise on the crossed product. Their agreement on
$B_{j+1}^H$ proves the commuting-square condition. For $x\in B_{j+1}$
and the first-leg matrix units $e_{ii}$, averaging over $H$ gives
\[
 x=2\sum_{i=1}^2 E_H(xe_{ii})e_{ii},
\]
since $h$ interchanges $e_{11}$ and $e_{22}$. Thus $B_{j+1}^H B_j$
spans $B_{j+1}$. Multiplication by the group unitaries then proves
nondegeneracy. The projection $e$ onto the canonical invariant line of the last two
tensor legs implements both horizontal expectations. In either row the
trace satisfies $\tau(xe)=\tau(x)/4$ for $x$ in column $j$, so the
basic construction embeds faithfully in column $j+2$. In each row the all-ones inclusion matrix repeats, since
each new leg contains both signs once. The next algebra therefore has
the block sizes of the basic construction, and these are the two Jones
towers starting at $j=1$. Their limits give $R^H\subset R\rtimes K$.

\smallskip\noindent\emph{The index-sixteen inclusions.}
Fix $w\in\T$ of infinite order. For finite $L\ge2$ take
$z_L=e^{\pi i/L}$, so that $z_L^2$ has order $L$, and put $z_\infty=w$.
Consider the tensor products
\[
 \mathcal C_L=\mathcal S(w)\otimes\mathcal S(z_L)=
 \begin{array}{ccc}
 M_4^{\oplus4}&\xrightarrow{\ j_w\otimes j_{z_L}\ }&M_{16}^{\oplus4}\\
 \big\uparrow{\scriptstyle\Delta\otimes\Delta}&&
 \big\uparrow{\scriptstyle\Delta\otimes\Delta}\\
 D\otimes D&\xrightarrow{\ \iota\otimes\iota\ }&E\otimes E .
 \end{array}
\]
Here $D\otimes D\simeq\C^4$ and $E\otimes E\simeq M_4^{\oplus4}$.
Every inclusion matrix is the $4\times4$ all-ones matrix and the trace
is the average of the four normalized matrix traces on the upper right.
Each subfactor has index $4\cdot4=16$. Each individual index-four
principal graph has a single edge at the root, so
Lemma~\ref{lem:product} gives irreducibility of the product. Its graph
is infinite because the first factor has graph $D_\infty$.

It remains to compare the graphs. For a genuine outer action the graphs depend only on the group
with its two marked subgroups \cite[\S3 and Theorem~5.1]{BDG}.
Interchanging $H$ and $K$ gives the dual graph \cite[\S4]{BH}.
Since $G_L$ has an automorphism interchanging its generating reflections,
the two graphs of each index-four inclusion are isomorphic.
By Lemma~\ref{lem:product}, on either side the even-to-odd adjacency matrix of the
product is the tensor product of the two factor matrices, each of norm $2$, so
the graph norm is $2\cdot2=4=\sqrt{[M:N]}$, proving amenability.
On each diagram the normalized vertex weights are $1$ at the leaves
and $2$ elsewhere, as follows from the eigenvector equation with
eigenvalue $2$ and root weight $1$. Root both diagrams at a leaf.
The truncation of $D_{L+2}^{(1)}$ through level $L-1$ agrees with that of
$D_\infty$, including its weights. At level $L$, the continuation of
the infinite arm is replaced by two terminal edges. By
Lemma~\ref{lem:product} this proves $P_L(n)\simeq P_\infty(n)$ for
every $n<L$.

To see that the difference at level $L$ survives the tensor product,
let $c_L(n)$ count rooted closed walks of length $2n$ on $\Gamma_L$.
A walk of length $2L$ reaching level $L$ must follow the unique path
to the vertex it reaches there and retrace it. The extra terminal edge
therefore gives
\[
 c_L(n)=c_\infty(n)\quad(n<L),\qquad c_L(L)=c_\infty(L)+1 .
\]
By Lemma~\ref{lem:product} the corresponding counts for $\mathcal C_L$
are $c_\infty(n)c_L(n)$. For $L<L'\le\infty$ these counts first differ
at $n=L$. In particular the principal graphs are pairwise nonisomorphic.
\end{proof}

For $L=2$ the index-four graph is $D_4^{(1)}$, the four-arm star.
It has four rooted closed walks of length four, while $D_\infty$ has
three. Thus $\mathcal C_2$ has $3\cdot4=12$ such walks and each
$\mathcal C_L$ with $L>2$ has $3^2=9$.

Every neighborhood of $P_\infty$ in $\mathscr P_\infty$ contains infinitely many isolated
pairs. Indeed, removing finitely many isolated pairs leaves an open neighborhood of
the nonisolated $P_\infty$, in which Theorem~\ref{th:topology} gives another isolated pair.
Thus each $P_\infty(n)$ has infinitely many isolated completions for the same cell data.

\begin{corollary}\label{cor:height}
For every $m\ge1$ there is an $m$-parameter family of Markov cells
with fixed data, giving irreducible inclusions of
infinite depth, whose space
of full weighted standard graph pairs has nonempty $m$th derived set and empty
$(m+1)$st derived set.
\end{corollary}

\begin{proof}
Tensor $\mathcal S(w)$ with $m$ Markov cells $\mathcal S(u_i)$, $u_i^2\ne1$.
Write $K=\{2,3,\ldots\}\cup\{\infty\}$ with the one-point compactification topology.
As in Proposition~\ref{pr:many}, both weighted graphs of the $i$th factor are
$\Gamma_{L_i}$ with $L_i=\operatorname{ord}(u_i^2)$, and every value in $K$ occurs.
Let $f:K^m\to\mathscr P$ give the weighted standard graph pair of the product.
At step $n$ each coordinate $L_i>n$ gives the same truncation as $L_i=\infty$.
Lemma~\ref{lem:product} therefore gives continuity of $f$. Since
\[
 (K^m)^{(j)}=\{(L_1,\ldots,L_m):\#\{i:L_i=\infty\}\ge j\},
\]
the $(m+1)$st derived set of $K^m$ is empty. The same bound holds for its image by
the proof of Theorem~\ref{th:topology}.

For the reverse bound, the image of a tuple with $j$ infinite coordinates
lies in the $j$th derived set of the image. Proceed by induction on $j$.
Replacing one infinite coordinate by the finite orders $L\to\infty$
produces a sequence in the preceding derived set converging to the given
pair. Its terms are distinct. Indeed the rooted walk counts on their principal graphs in each
degree are $c_L(n)$ times the same positive integer, and the sequences
$(c_L(n))_{n\ge1}$ are distinct by Proposition~\ref{pr:many}. Taking all $m$
coordinates infinite proves the assertion.
\end{proof}

\subsection{The weights at step two}

For arbitrary subfactors even the vertex weights at step two can vary
continuously with the index and the unweighted standard graph pair fixed.

\begin{proposition}\label{pr:outside}
For every $\delta>4$ there exists a family of irreducible subfactors of index
$\delta^2$ and infinite depth with a common unweighted standard graph pair
such that their weighted truncations $\Gamma(2)$ represent
$2^{\aleph_0}$ isomorphism classes.
\end{proposition}

\begin{proof}
For $a>2$, Popa's construction by free Markov traces gives a subfactor of
index $a^2$ whose higher relative commutants are generated by the Jones
projections. Its principal graph and its dual principal graph are both $A_\infty$
\cite[Theorem~6.7]{Markov}.
Take two such inclusions, of indices $a^2,b^2$, where
$2<a<\sqrt\delta$ and $b=\delta/a$. Their tensor product is irreducible.
Each of its two unweighted graphs is the component of the pair of roots
in the product of two copies of $A_\infty$, with an edge corresponding to
one step in each copy. This description is independent of $a$ and $b$.

The second relative commutant on the principal side is
$\C^2\otimes\C^2$. Its four minimal projections are the products of the
Jones projection or its complement in each factor, with traces
\[
 \delta^{-2},\qquad a^{-2}-\delta^{-2},\qquad
 b^{-2}-\delta^{-2},\qquad 1-a^{-2}-b^{-2}+\delta^{-2}.
\]
The first trace is the smallest and the last is the largest. The middle
two recover $\{a,b\}$, hence $a$, since $a<b$. The weights in degree two
are these traces multiplied by $\delta^2$, including the root of weight one.
\end{proof}

Bisch's irreducible hyperfinite inclusion $P\subset Q$ of index $9/2$ \cite{BiRat}
gives an obstruction already at step two. Tensor with an outer fixed-point inclusion
$R^{C_2}\subset R$ and set
\[
 N=P\overline\otimes R^{C_2},\qquad L=Q\overline\otimes R^{C_2},\qquad
 M=Q\overline\otimes R .
\]
Then $[M:N]=9$ and the intermediate projection $e_L\in N'\cap M_1$ has trace
$[M:L]^{-1}=1/2$ \cite{Bi}. Thus $9\tau(e_L)=9/2$, whereas
Proposition~\ref{pr:trace} requires $9\tau(p)\in\Z$ for a presentation by a Markov cell.
The weighted $\Gamma(2)$ detects this obstruction. The path counts give the block sizes
of $N'\cap M_1$ and \eqref{eq:weight} gives the minimal traces.

Stojanovic's example of index $16/3$ \cite{Stoj}, tensored with the cyclic inclusion of
index three, gives $[M:N]=16$ and $\tau(e_L)=1/3$. Both products have infinite depth. Their first factors have rational nonintegral index, whereas finite-depth indices are
algebraic integers, and tensoring preserves infinite depth by the product graph formula.

Even at finite depth the weighted standard graph pair can carry less information than the
standard invariant. For instance, the fixed-point inclusions for outer
actions of $C_4$ and $C_2\times C_2$ have the same weighted standard graph pair. On each side the graph is the four-arm star
rooted at a tip. The multiplication of the four invertible
objects on the dual side recovers the group and distinguishes their
standard invariants.

\subsection{Unweighted principal graphs at indices eight and six}

For a countably infinite group $\Pi=\langle H,K\rangle$ with $H,K$ finite and
$H\cap K=\{1\}$, we use its outer Bernoulli shift on
$R=\overline\bigotimes_{\Pi}(M_2(\C),\tau)$ to form the hyperfinite inclusion
$R^H\subset R\rtimes K$ of index $|H||K|$.

We will use the following consequence of a calculation of Bisch, Das and Ghosh. Let a
countable group $\Pi$ generated by finite subgroups $H,K$ act outerly on a $\mathrm{II}_1$ factor
$S$. For the inclusion $S^H\subset S\rtimes K$, the number $c_\Pi(m)$ of rooted closed walks of
length $2m$ in the principal graph is
\begin{equation}\label{eq:outside-walks}
 c_\Pi(m)=\#\{(k_1,h_1,\ldots,k_m,h_m)\in(K\times H)^m
              \mid k_1h_1\cdots k_mh_m=1\}.
\end{equation}
Indeed $c_\Pi(m)=\dim\PP_{m,+}$, and the displayed words index a basis of that algebra \cite[\S3
and Theorem~5.1]{BDG}. Suppose a quotient of $\Pi$ preserves the two marked subgroups. Every
identity tuple survives in the quotient. If the kernel is nontrivial, write a nonidentity
element of the kernel as an alternating word, inserting identity letters at the ends if
necessary. The rooted walk count then strictly increases for at least one $m$.

\begin{proposition}\label{pr:eight}
At index eight there are continuum many distinct unweighted principal
graphs of irreducible amenable subfactors of the hyperfinite factor.
One such graph has a noncomputable sequence of closed-walk counts and
hence cannot occur for any Markov cell as in
Theorem~\ref{th:main}. At index six there are continuum many distinct
unweighted principal graphs of irreducible subfactors of the hyperfinite
factor. In both families all inclusions have infinite depth.
\end{proposition}

\begin{proof}
For $A\subset\Z_{>0}$ take the group $W_A$ on involutions
$a_i$, $i\in\Z$, subject to
\[
 [[a_i,a_j],a_k]=1\quad(i,j,k\in\Z),\qquad
 [a_i,a_j]=1\quad(|i-j|\in A).
\]
Every commutator $[a_i,a_j]$ is central, and its square is
$[a_i^2,a_j]=1$. Thus a word in $d$ of the generators can be collected into an
ordered product of those generators followed by their pairwise commutators, all
with exponents in $\{0,1\}$. The subgroup they generate has order at most
$2^{d+\binom d2}$, and $W_A$ is locally finite. Moreover, for $n>0$,
\begin{equation}\label{eq:outside-test}
                     [a_0,a_n]=1\quad\Longleftrightarrow\quad n\in A .
\end{equation}
The forward implication is the one requiring proof. If $n\notin A$, send
$a_0,a_n$ to two noncommuting reflections of the dihedral group of order eight
and all other generators to $1$. Every relator is respected since the
commutators in that group are central and the pair at distance $n$ is
unconstrained.

Let $D_\infty=\langle r,s\mid r^2=s^2=1\rangle$ act on $W_A$ by
$r(i)=-i$ and $s(i)=1-i$. These permutations preserve distances. In
$G_A=W_A\rtimes D_\infty$ put $H=\langle r,a_0\rangle$ and $K=\langle s\rangle$.
The element $a_0$ is nontrivial, as is seen by mapping only $a_0$ nontrivially
to $C_2$. Since $r$ fixes $a_0$, we have $H\simeq C_2\times C_2$ and
$K\simeq C_2$. Projection onto $D_\infty$ shows that $H\cap K=\{1\}$.
Moreover $t=sr$ sends $i$ to $i+1$, so $H$ and $K$ generate $G_A$.
Both $W_A$ and $D_\infty$ are amenable, hence so is $G_A$.
For the principal graph $\Gamma_A$ of the Bernoulli group-type inclusion,
it follows from \cite[Theorem~4.9]{BH} that
\[
                \|\Gamma_A\|^2=|H||K|=8.
\]
This is precisely the amenability condition for its standard $\lambda$-lattice
in \cite[Definition~4.3\textup{(2)}]{WRep}.

If $A\subsetneq B$, the quotient $G_A\to G_B$ identifies each of the two
marked subgroups with its namesake. Thus the two counts in
\eqref{eq:outside-walks} are taken on the \emph{same} finite set
$(K\times H)^m$. Every tuple with product $1$ in $G_A$ still has product $1$
in $G_B$. Choose $n\in B\setminus A$. By \eqref{eq:outside-test} the word
$[a_0,t^na_0t^{-n}]$ is nontrivial in $G_A$ and trivial in $G_B$. Express
it in alternating letters from $K$ and $H$, inserting identity letters at
the ends as needed. Its tuple yields
\[
 c_{G_A}(m)\le c_{G_B}(m)\quad\text{for every }m,\qquad
 c_{G_A}(m_0)<c_{G_B}(m_0)\quad\text{for some }m_0.
\]
Hence the rooted principal graphs are nonisomorphic, even with vertex
dimensions forgotten. Enumerate $\Q$ as $(q_n)_{n\ge1}$ and put
$A_x=\{n:q_n<x\}$ for $x\in\mathbb R$. Density of $\Q$ gives
$A_x\subsetneq A_y$ whenever $x<y$, so the rooted closed-walk counts distinguish the unweighted principal graphs themselves.

For the noncomputable example take $A$ to be the set of indices of Turing
machines that halt on their own input, in a fixed effective enumeration.
The relators of $G_A$ can be recursively enumerated, using
$a_i=t^ia_0t^{-i}$. Hence proofs that a given word is the identity can
also be enumerated. If $c_{G_A}(m)$ were computable, one could run this
enumeration on all the tuples in \eqref{eq:outside-walks} until precisely
$c_{G_A}(m)$ distinct tuples had been proved trivial. This decides the
identity for every alternating word. Applied to $[a_0,t^na_0t^{-n}]$ it
would decide membership in $A$, by \eqref{eq:outside-test}.
Corollary~\ref{cor:compute} now excludes this graph.

For index six take $P=C_2*C_3$. By Ol'shanskii's theorem
\cite[Theorem~3]{Ol}, this non-elementary hyperbolic group has a free
subgroup $F=\langle b_q\mid q\in\Q\rangle$ such that
$F\cap\langle\!\langle D\rangle\!\rangle_P=D$ for every normal subgroup
$D$ of $F$. Let $P_x$ be the quotient of $P$ obtained by killing $b_q$
for $q<x$. The images of the $b_q$ for $q\ge x$ freely generate a subgroup
of $P_x$. In particular $P_x$ is infinite, so the images of the two
cyclic factors have orders two and three and intersect trivially.
For $x<y$ the kernel of $P_x\to P_y$ contains the nontrivial image of
$b_q$ whenever $x<q<y$. Formula~\eqref{eq:outside-walks} again
distinguishes the graphs.
\end{proof}

Popa asks in \cite[\S6.3.4, p.~210]{WRep} about the cardinalities of two sets.
One is the set $\mathcal C^a$ of indices of irreducible subfactors with
an amenable graph. The other is the set $\mathscr G^a$ of isomorphism classes
of amenable standard $\lambda$-lattices realized in the hyperfinite factor. The
following corollary answers the question for $\mathscr G^a$. Since every member of
our family has index eight, the cardinality and limit-point questions about
$\mathcal C^a$ are separate.

\begin{corollary}\label{cor:amenable-cardinality}
The subset of $\mathscr G^a$ realized by irreducible subfactors of the
hyperfinite $\mathrm{II}_1$ factor at $\lambda^{-1}=8$ has cardinality $2^{\aleph_0}$.
Consequently $|\mathscr G^a|=2^{\aleph_0}$.
\end{corollary}
\begin{proof}
An isomorphism of standard lattices preserves $\dim(N'\cap M_{m-1})$ for
every $m$. These dimensions are the rooted closed-walk counts in
\eqref{eq:outside-walks}, so Proposition~\ref{pr:eight} gives the lower
bound. For the upper bound, choose matrix units at the countably many
levels of a standard lattice. The algebras, inclusions, traces and Jones
projections are then specified by a countable sequence of complex numbers.
\end{proof}

Grigorchuk's groups $G_\omega$ of intermediate growth have $2^{\aleph_0}$ pairwise
inequivalent word-growth functions \cite[\S2 and Theorem~7.2(1)]{Grig}. They are amenable
and generated by
\[
 H=\langle a\rangle\simeq C_2,\qquad
 K=\{1,b_\omega,c_\omega,d_\omega\}\simeq C_2\times C_2 .
\]
On the binary tree $a$ interchanges the first-level vertices, whereas every conjugate
of $K$ fixes them. Hence $H\cap gKg^{-1}=\{1\}$ for every $g$. By
\cite[Proposition~4.2 and the remark following it]{BH}, the odd vertices of the
principal graph of $R^H\subset R\rtimes K$ are indexed by $H\backslash G_\omega/K$.

For the generating bimodule $X$, the labels in $(X\overline X)^mX$ are the double cosets
meeting $(KH)^m$. Let $v(m)$ count these vertices in $\Gamma(2m+1)$ and $B(m)$ be the
word ball of radius $m$ in $H\cup K$. Each double coset has eight elements, and
$B(m)\subseteq(KH)^m\subseteq B(2m)$. Hence
\[
                       |B(m)|/8\le v(m)\le |B(2m)|.
\]
Isomorphic rooted graphs would give the same $v(m)$ and hence equivalent
group growth. Consequently these earlier constructions also yield continuum
many distinct principal graphs. Proposition~\ref{pr:eight} gives a different
proof using locally finite-by-dihedral groups and distinguishes the graphs
by the dimensions of the higher relative commutants. It also gives an
example for which this dimension sequence is noncomputable.

By Theorem~\ref{th:main}, all but countably many graphs in each family
are excluded from the class arising from Markov cells.
Bisch, Nicoar\u a and Popa constructed a continuous family of pairwise
nonisomorphic hyperfinite subfactors of index six with a common standard
invariant \cite{BNP}. In the index-six family above the principal graphs
themselves distinguish the inclusions.

\section{The first two rows of the standard lattice}\label{sec:diagrams}

The weighted standard graph pair $(\Gamma,\Gamma')$ describes the inclusions within the two rows of \eqref{eq:rows}. To
recover the standard lattice one must also specify how the rows are embedded one in the other.
The diagram in question is
\[
 \begin{array}{ccccccc}
 \PP_{1,+}&\subset&\PP_{2,+}&\subset&\cdots&\subset&\PP_{n,+}\\
 \cup&&\cup&&&&\cup\\
 \PP_{0,-}&\subset&\PP_{1,-}&\subset&\cdots&\subset&\PP_{n-1,-}.
 \end{array}
\]
We include the initial scalar $\PP_{0,+}$, the normalized trace, and the Jones projections with
their indices. An isomorphism intertwines all the displayed inclusions and preserves the trace
and the indexed projections.

\begin{corollary}\label{cor:TL}
For fixed index $\lambda^{-1}\in\mathcal J$ and fixed $n$ there are only finitely many possibilities for each separate row
through column $n$, including its trace and its Jones projections. If $\PP_{n-1,-}$ is generated
by the identity and its Jones projections, the same assertion holds for the two rows with their
vertical inclusions.
\end{corollary}
\begin{proof}
By Theorem~\ref{th:main}\textup{(i)} there are finitely many traced inclusion matrices at
each step. Fix three successive algebras $A\subset B\subset C$ and the earlier marked
row. An admissible Jones projection represents in $C$ the generator $e$ of the universal
unital $C^*$-algebra generated by $B$ and a projection subject to
\[
 [e,A]=0,\qquad ebe=E_A(b)e\quad(b\in B).
\]
Every word reduces to the span of $B+BeB$, so this algebra is finite dimensional. Its
representations in each block of $C$ are classified by multiplicities, with finitely many
choices at the given block size. For two representations agreeing on $B$, an
intertwining unitary lies in $B'\cap C$. Induction therefore gives finiteness with all
earlier Jones projections marked.

If the terminal lower algebra is generated by its Jones projections and the identity,
their prescribed images determine its vertical embedding. Restriction gives every
earlier vertical map.
\end{proof}

The next case shows how the commuting-square relation can determine the remaining embedding up
to a finite choice even after a new projection occurs in the lower row.

\begin{proposition}\label{pr:two}
Suppose $N\subset M$ is irreducible, $\PP_{2,+}=\C^3$, and every principal graph vertex at distance
three from the root is reached by a unique path of length three. For fixed traced rows and
vertical inclusion multiplicities there are only finitely many possibilities for the diagram
through column three.
\end{proposition}
\begin{proof}
There is one old vertex in degree three. Since there are three minimal projections in degree
two, the old vertex gives a block $M_3(\C)$. Each new vertex gives a scalar block. Thus
$C=\PP_{3,+}=M_3(\C)\oplus\C^s$. The two degree-two spaces have the same dimension by rotation
\cite{Jo}, so $A=\PP_{2,+}$ and $D=\PP_{2,-}$ are both isomorphic to $\C^3$. It remains to
determine $D\subset C$.

The common Jones projection $e_2$ is minimal in $D$ and supported on the old block
$M_3(\C)$. On $L^2(A,\tau)$ it projects onto $\xi=(\sqrt{t_1},\sqrt{t_2},\sqrt{t_3})$
in the normalized basis of minimal projections $f_i$ of $A$, where $t_i=\tau(f_i)$.
Let $q$ be one of the remaining minimal projections of $D$. The vertical multiplicities
fix its rank in $M_3(\C)$ and its values on the scalar blocks. Since
$E_{M_1}(q)\in M'\cap M_1=\C$, we have
\[
                     \tau(f_iq)=t_i\tau(q)\qquad(1\le i\le3).
\]
Subtracting the known scalar-block contributions fixes the diagonal of the component
$q_0$ in $M_3(\C)$.

As $q_0e_2=0$, $q_0$ lies in the four-dimensional real space of Hermitian operators on
$\xi^\perp$. The three diagonal functionals on this space are independent. Indeed, if
$\operatorname{diag}(a_i)$ compresses to zero on $\xi^\perp$, evaluation on
$\sqrt{t_j}\,\varepsilon_i-\sqrt{t_i}\,\varepsilon_j$ gives
\[
        a_i/t_i+a_j/t_j=0\quad(i\ne j),\qquad\text{hence }a_1=a_2=a_3=0.
\]
The prescribed diagonal cuts out an affine line, while the fixed rank prescribes
$\|q_0\|_{\mathrm{HS}}^2=\operatorname{rank}q_0$. The line meets this sphere in at most
two points. The images of $q$ and $e_2$ determine $D\subset C$.
\end{proof}

For fixed Markov cell data, stratify the coordinates of Section~\ref{sec:global} by
the ranks in Lemma~\ref{lem:field}. In trace-orthonormal bases record the multiplication,
involution, traces, inclusions and marked projections through column $n$. These coordinates
and the orthonormality conditions are semialgebraic. For each choice of dimensions let $U$
be the product of the unitary change-of-basis groups and $x$ the tuple of coefficients.
The compact orbit $Ux$ has a unique lexicographic minimum. The condition
\[
                     x\le_{\mathrm{lex}}u x\qquad(u\in U)
\]
selects one point per orbit and is semialgebraic by real quantifier elimination \cite{BCR}.

Fix a preceding diagram through column $n-1$. Requiring the restriction to be isomorphic
to it is another semialgebraic condition, using its coefficients as constants. The
resulting set of extension classes is therefore finite or has cardinality $2^{\aleph_0}$,
since an infinite semialgebraic set contains a cell of positive dimension. Whether the
set is always finite for fixed cell data remains open.

\subsection{Group-type subfactors}
Let $N=S^H\subset S\rtimes K=M$ be irreducible, with $H,K$ finite and acting outerly on
the $\mathrm{II}_1$ factor $S$. Let $\Pi$ be the group their images generate in
$\operatorname{Out}(S)$. The simple $S$--$S$ bimodules generated by $N\subset S\subset M$
are the automorphism bimodules indexed by $\Pi$. They generate $\GrVec_\Pi^\omega$, the
category of finite-dimensional $\Pi$-graded Hilbert spaces with scalar associator
$\omega\in Z^3(\Pi,\T)$.

The two actions trivialize $\omega$ on $H$ and $K$, specifying the multiplications on
$A_J=\bigoplus_{g\in J}g$ for $J=H,K$. The generating bimodule of $N\subset M$ is the
$A_H$--$A_K$ bimodule $A_H\otimes A_K$ \cite{BH}, \cite[Introduction and \S4]{BDGR}.

\begin{proposition}\label{pr:group}
Fix a first vertical inclusion matrix $B$ and an integer $n\geq1$. Among the group-type
subfactors arising from Markov cells with first vertical inclusion matrix $B$, only finitely many isomorphism classes
of the first two rows of the standard lattice through column $n$ occur.
\end{proposition}
\begin{proof}
The embedding into the graph planar algebra of $B$
\cite[Theorem~5.1]{BC} gives an action of the even category at $N$ on
the semisimple category with one simple object $m_i$ for each even
vertex of $B$. For the passage from the graph planar algebra embedding to this action see also
\cite[\S7.2]{Chen}. Indeed, the $(i,j)$ coefficient of a projection is its
range on paths from $i$ to $j$. Concatenation of paths implements
tensor product and compression to the ranges implements composition
of intertwiners. The multiplicity matrix of $X\bar X$, for
$X={}_NL^2(M)_M$, is therefore $BB^t$.

The algebra object $A={}_NL^2(S)_N$ is a summand of $X\bar X$. Passing
to its right modules in the vertex category gives an action of the
category at $S$, with an $A$--$A$ bimodule acting by tensor product over $A$.
Every simple right module occurs in a free module $m_i A$. In fact the
action map onto a module splits by separability of $A$, and its
underlying object is a sum of vertex simples. The number of module
simples is at most
\[
 \sum_i\dim\End_A(m_iA)
 =\sum_i\dim\operatorname{Hom}(m_i,m_i A)
 \leq\Tr(BB^t).
\]
The last inequality compares diagonal multiplicities for $A$ and
$X\bar X$. This argument uses only the standard invariant with its
specified intermediate projection, which cuts out the
subalgebra $A$ of the canonical algebra $X\bar X$, with multiplication
induced from the latter. In particular it applies to this marked
invariant in any realization by a Markov cell.

Each $g\in \Pi$ permutes the module simples. On an orbit $O$, unitary identifications of
their images give scalar associativity maps. By the pentagon, the image of $\omega$ under the constant-function inclusion
$\T\hookrightarrow\operatorname{Map}(O,\T)$ is a coboundary. The opposite action gives
the inverse cocycle and the same conclusion. The $\Pi$-equivariant product map
\[
       \operatorname{Map}(O,\T)\longrightarrow\T,\qquad
                             f\longmapsto\prod_{x\in O}f(x)
\]
takes this cocycle to $\omega^{|O|}$, so $|O|[\omega]=0$. Evaluation at $x\in O$ is
equivariant for its stabilizer. Hence $[\omega]$ restricts trivially to the stabilizer
and to the kernel of the permutation action.

Put $E=\operatorname{lcm}\{1,\ldots,\Tr(BB^t)\}$. Taking pointwise
$E$th roots of a cochain trivializing $\omega^E$ gives a representative
of $[\omega]$ with values in the $E$th roots of unity. In this gauge a
subgroup trivialization $a_J$ has $a_J^E\in Z^2(J,\T)$. Restriction
and transfer give $|J|H^2(J,\T)=0$, so $a_J^{E|J|}$ is a
coboundary. Taking pointwise $E|J|$th roots of the corresponding
one-cochain, and changing basis in $A_J$, gives a trivialization with
values in the $E|J|$th roots of unity.

Since $|H||K|=\|B\|^2$, there are finitely many choices of the two subgroup tables.
Through column $n$, balancing the alternating tensor words over $H$ or $K$ uses finite
subgroup averages. The endomorphism algebras, the two inclusions by tensoring, their
traces and the Jones projections are computed from these averages, the subgroup
actions and the evaluation and coevaluation maps.

In homogeneous bases these formulas use products of words of bounded length in $H,K$
and values of $\omega,a_H,a_K$ on their intermediate products. There are finitely many
partitions of this word list by equality in $\Pi$. For each partition, the preceding
root-of-unity bounds leave finitely many cochain values. These choices determine both
traced rows with their inclusions and indexed Jones projections.
\end{proof}

\section{Countable multi-matrix commuting squares}\label{sec:countable}

We extend the finiteness result of Theorem~\ref{th:main}\textup{(i)} to commuting
squares whose corners are countable von Neumann direct sums of full matrix algebras.
The inclusion graphs of the starting square may now be infinite. Fixing the first
vertical inclusion graph still gives finiteness of the weighted truncations at each
level. We also show how to detect $A_\infty$ principal graphs from this inclusion graph.

We use the notation of \eqref{eq:square}. Each corner consists of the bounded
families in a product $\prod_v M_{b_v}(\C)$, with $b_v<\infty$. The inclusions
are unital and normal, and $\tau$ is a faithful normal tracial state. We assume the
square is symmetric in the sense that the conditional expectations commute as in \eqref{eq:square},
and the span of $A_{1,0}A_{0,1}$ is weakly dense in $A_{1,1}$. All four inclusion
graphs are connected and locally finite with bounded adjacency operators.
The horizontal and vertical Markov indices are finite and scalar, and the first two
horizontal limits form an extremal $\mathrm{II}_1$ subfactor $N\subset M$ whose
Jones index is the vertical Markov index. The basic construction in both directions
gives the grid $(A_{i,j})$ as before \cite[\S\S13--17]{Schou}.
The horizontal limits form the Jones tower of $N\subset M$, since each common
vertical Jones projection implements the expectation on the union of the columns
and generates the next row limit together with the preceding one.

Write $\Lambda$ for the inclusion graph of $A_{0,0}\subset A_{1,0}$, with
$A_{0,0}$ on the even side. If $t,s$ are the two vectors of minimal traces and
$D$ is the adjacency operator of $\Lambda$, the Markov equations give
\[
       D\mu=\delta\mu,\qquad \mu=(t,\delta s),\qquad \delta=[M:N]^{1/2}.
\]
The trace is finite, so $\mu$ is strictly positive and summable. On a connected
graph such an $\ell^2$ eigenvector is unique up to scale and its eigenvalue is
$\|D\|$ \cite[\S18]{Schou}. Thus $\Lambda$ determines $\delta$ and all ratios
$\mu_w/\mu_v$. Let $m_n(v,w)$ count length-$n$ walks in $\Lambda$, with edge
multiplicities.

\begin{theorem}\label{th:path-embedding}
Fix $n\ge0$ and a vertex $v$ of $\Lambda$. Take the sign $+$ for $v$ even
and $-$ for $v$ odd. There is a unital trace-preserving $*$-embedding
\[
    \PP_{n,\pm}\ \lhook\joinrel\longrightarrow\
    F_n(v)=\bigoplus_{w:\,m_n(v,w)>0}M_{m_n(v,w)}(\C),
    \qquad \tau_v(e_w)=\frac{\mu_w}{\delta^n\mu_v},
\]
where $e_w$ is a minimal projection in the $w$-summand.
\end{theorem}
\begin{proof}
Put $i=0$ or $1$ according to the parity of $v$, and set $U_j=A_{i,j}$,
$V_j=A_{i+n,j}$. Thus $U_\infty'\cap V_\infty=\PP_{n,\pm}$. Let $z_k$
be the central unit of the $v$-block in $U_{2k}$.
In every even column the vertical multiplicities alternate between the original
inclusion matrix and its transpose. Hence the $v$-block occurs $m_n(v,w)$ times
in the terminal $w$-block. It follows that $z_k(U_{2k}'\cap V_{2k})$ is
isomorphic to $F_n(v)$. In the normalized corner trace a minimal projection
of the $w$-summand has trace equal to the terminal minimal trace divided by
the initial minimal trace. In column zero this is $\mu_w/(\delta^n\mu_v)$.
Each pair of horizontal steps multiplies both traces by the same Markov factor,
so the identification preserves this trace for every $k$.

By Schou's block-trace estimate \cite[Proposition~17.1 and Remark~17.2]{Schou},
$\inf_k\tau(z_k)>0$. For $x\in U_\infty'\cap V_\infty$ put
$\Phi_k(x)=z_k E_{V_{2k}}(x)$, viewed in $F_n(v)$. Bimodularity places
$E_{V_{2k}}(x)$ in $U_{2k}'\cap V_{2k}$. Since $U_\infty$ is a factor,
$E_{U_\infty}(x)=\tau(x)1$, so $\tau(z_kx)=\tau(z_k)\tau(x)$.
Thus $\Phi_k$ is unital and trace-preserving. The expectations
$E_{V_{2k}}(x)$ converge to $x$ in $2$-norm and are bounded in operator norm.
Hence $E_{V_{2k}}(xy)-E_{V_{2k}}(x)E_{V_{2k}}(y)\to0$ in $2$-norm.
Compression by $z_k$ increases this norm by at most $\tau(z_k)^{-1/2}$ when
the corner trace is normalized. The domain is finite dimensional by finite
index, and $F_n(v)$ is finite dimensional by local finiteness. A subsequence
therefore converges on a basis to a unital trace-preserving $*$-homomorphism.
Faithfulness of the trace gives injectivity.
\end{proof}

\begin{theorem}\label{th:countable-finite}
Fix $n\ge0$. Only finitely many isomorphism classes of weighted standard graph
pairs through level $n$ occur under each of the following hypotheses.
\begin{enumerate}
\item[\textup{(i)}] The graph $\Lambda$ is fixed.
\item[\textup{(ii)}] The Jones index is fixed and the subfactor has finite depth.
\item[\textup{(iii)}] The Jones index is fixed and is at most $21/4$.
\end{enumerate}
\end{theorem}
\begin{proof}
In all three cases \eqref{eq:degree} bounds the unweighted truncations.
For \textup{(i)}, choose one vertex of each parity in $\Lambda$.
For each such $v$ and each projection $p\in\PP_{j,\pm}$ of the corresponding sign,
Theorem~\ref{th:path-embedding} gives integers $0\le k_w\le m_j(v,w)$ such that
\begin{equation}\label{eq:countable-path-trace}
     \tau(p)=\sum_{w:\,m_j(v,w)>0} k_w\frac{\mu_w}{\delta^j\mu_v}.
\end{equation}
The sum gives finitely many possibilities for each $j\le n$. By
\eqref{eq:weight} this also bounds the list of vertex weights.

For \textup{(ii)}, each graph is finite and its normalized Perron vector is
defined over $K=\Q(\delta)$, by the weight equation and the root normalization.
Let $X$ label a vertex of weight $d_X$. Left tensor multiplication by
$X\overline X$ on the finitely many simple bimodules on its left even side has
a nonnegative integral matrix with positive dimension vector and eigenvalue
$d_X^2$ \cite[\S8]{ENO}. Thus $d_X^2\in K$ is an algebraic integer and all its
conjugates have modulus at most $d_X^2$. At distance $j\le n$ the weight
equation gives $d_X\le\delta^j$. The minimal-polynomial bound used in
Proposition~\ref{pr:trace} now gives finitely many possibilities for $d_X^2$
and hence for $d_X$.

For \textup{(iii)}, if $\delta\le2$ and $\Lambda$ were infinite, then
$\|D\|\ge2$ by the presence of arbitrarily long paths. The only infinite
connected graphs of norm two are $A_\infty$, $A_{\infty,\infty}$ and $D_\infty$
\cite[Ch.~1]{GHJ}. Along a simple infinite arm the eigenvector equation at
two makes $\mu$ affine in the distance, which is incompatible with strict
positivity and summability. Hence $\Lambda$ is finite. Local finiteness and
connectedness of the horizontal inclusion graphs then force both right-hand
corners to be finite dimensional as well, so Theorem~\ref{th:main}\textup{(i)}
applies. If $4<[M:N]\le21/4<3+2\sqrt2$, extremality implies irreducibility
\cite[\S2.2]{WRep}. The small-index classification
\cite[Theorem~A and Appendix~A.3]{AMP} leaves only finitely many exceptional
standard invariants in this interval besides TLJ. Each determines
its standard weights, as does TLJ at the prescribed index.
\end{proof}

\begin{theorem}\label{th:detect-ainfty}
Suppose $N\subset M$ is irreducible and $[M:N]>4$. If, for every $n\ge1$,
$\Lambda$ has a vertex of each parity whose radius-$n$ ball is a simple path
of length $2n$ centered at that vertex, then $\Gamma=\Gamma'=A_\infty$
and the standard invariant is TLJ.
\end{theorem}
\begin{proof}
From either center the numbers of length-$n$ walks to the possible endpoints
are $\binom n0,\ldots,\binom nn$. Theorem~\ref{th:path-embedding} gives
\[
      \dim_\C\PP_{n,\pm}\le\sum_{j=0}^n\binom nj^2=\binom{2n}{n}\le4^n .
\]
The bound $4^n$ also follows from Schou's relative commutant estimate
\cite[Theorem~17.4]{Schou}, since the sum of the walk multiplicities is $2^n$.
These dimensions count the closed walks of length $2n$ at the two roots.
If a finite connected subgraph had norm $b>2$, its Perron vector would give
at least $c b^{2n}$ closed walks at any fixed vertex for some $c>0$.
A path of fixed length from the root to that vertex and its reverse would
contradict the bound above as $n\to\infty$. Taking the supremum over finite
subgraphs shows that both graph norms are at most two.

A finite principal or dual principal graph would have norm $\delta>2$ by its
weight equation. Both graphs are therefore infinite. Of the three infinite
graphs of norm two listed above, $A_{\infty,\infty}$ is excluded by
irreducibility, since the root has degree one. Both remaining graphs have
an $A_\infty$ tail. Popa's tail theorem \cite{PopaTail}, applied to
$N\subset M$ and to $M\subset M_1$, now gives $\Gamma=\Gamma'=A_\infty$.
The rooted closed-walk numbers are the Catalan numbers. At $\delta>2$ these
are the dimensions of the TLJ algebras generated by the Jones
projections \cite{GHJ}, so those algebras exhaust both rows. On each graph the
standard weights satisfy $d_0=1$, $d_1=\delta$ and $d_{j+1}=\delta d_j-d_{j-1}$.
\end{proof}

For Stojanovic's four rational-index examples, Theorem~\ref{th:detect-ainfty}
recovers the following result of Bisch and Nicoar\u a
\cite[\S8.6, Table~4]{BNPet}, which answered the question posed in
\cite[\S2.5, p.~58]{Stoj}.

\begin{corollary}\label{cor:stoj-graphs}
Stojanovic's subfactors of indices $16/3$, $25/4$, $36/5$ and $64/7$ have
principal and dual principal graphs $A_\infty$ and a TLJ standard invariant.
\end{corollary}
\begin{proof}
In each construction the first vertical graph is a star with one simple
infinite arm \cite[(2.3) and Theorem~2.12]{Stoj}. Vertices sufficiently far
along this arm supply the balls of both parities in Theorem~\ref{th:detect-ainfty}.
\end{proof}
The same argument shows that the index-$9/2$ subfactor of \cite{BiRat} has principal graph $A_\infty$.

\begin{proposition}\label{pr:countable-star}
Suppose $\Lambda$ has a central vertex of degree $s\ge4$, with $s-1$ leaves
and one simple infinite arm. Then
\[
       [M:N]=\frac{(s-1)^2}{s-2},\qquad
       (s-1)^n\tau(p)\in\Z\quad\text{for every projection }p\in\PP_{n,\pm}.
\]
\end{proposition}
\begin{proof}
Put $q=(s-2)^{-1/2}$ and $b=q+q^{-1}$. Give the center weight $1$, each
leaf weight $b^{-1}$, and the vertex at distance $k\ge1$ on the infinite
arm weight $q^k$. The equation at the center is $b=(s-1)b^{-1}+q$.
The leaf and arm equations also hold, so uniqueness of the positive summable
eigenvector gives $\delta=b$. Squaring gives the index formula.
Choose $v$ of the required parity more than $n$ edges from the center on the
infinite arm. Along any length-$n$ walk from $v$ to $w$, the ratio
$\mu_w/(\delta^n\mu_v)$ is a product of $n$ factors, each either
$q/\delta=1/(s-1)$ or $q^{-1}/\delta=(s-2)/(s-1)$.
The trace assertion follows from \eqref{eq:countable-path-trace}.
\end{proof}
For Bisch's example this gives $3^n\tau(p)\in\Z$. Already for $p=1$ at
level two, $[M:N]\tau(p)=9/2$, so the algebraic-integrality conclusion of
Proposition~\ref{pr:trace} need not hold for countable multi-matrix squares.

\appendix
\section{Infinitely many extensions of the first two rows with a fixed weighted standard graph pair}\label{sec:twist}

In Proposition~\ref{pr:many} the four inclusion matrices are fixed and the weighted
standard graph pair varies. Here we construct a family of irreducible standard invariants of index
$16$ with a common weighted standard graph pair $(\Gamma,\Gamma')$ of infinite
depth. The embeddings between the first two rows of the standard lattices already
give distinct isomorphism classes at a finite step.

Let $H$ be the determinant-one diagonal sign matrices in dimension
three, let $w=(1,1,1)$, and put $K=T_w H T_{-w}$, where $T_w$ is
translation by $w$. In affine coordinates $g=(b_g,R_g)$ the group
$\Pi=\langle H,K\rangle$ is $\Lambda\rtimes H$, where $\Lambda$ is the
lattice generated by the $H$-translates of $w-Rw$, $R\in H$. Set
\[
 c(g,h,k)=\det(b_g,R_g b_h,R_{gh} b_k),\qquad
 \omega_t(g,h,k)=\exp(2\pi i t c(g,h,k)),\quad 0\leq t\leq1.
\]
Trilinearity, $b_{gh}=b_g+R_g b_h$, and $\det R_g=1$ give
$\partial c=0$. On $H$ take the trivialization $1$. On $K$ the real
cocycle $c$ is a coboundary by finite-group averaging. Exponentiating
a fixed normalized real cochain with the appropriate sign gives
trivializations $a_{K,t}$ continuous in $t$. We use the convention
$a(g,h)a(gh,k)=\omega_t(g,h,k)a(g,hk)a(h,k)$ for subgroup
multiplication coefficients.

Let $\mathcal G_t$ be the standard invariant of $A_H\otimes A_K$ in this construction.
Since $H\cap K=\{1\}$, the homogeneous spaces over $HK$ are one-dimensional. The two
subgroup actions are transitive together, so the generator is simple, of statistical
dimension $\sqrt{|H||K|}=4$. Its alternating words meet infinitely many double cosets,
since $\Pi=\langle H,K\rangle$ is infinite and $H,K$ are finite. Thus $\mathcal G_t$ has
infinite depth.

The endomorphisms of these words with their standard duality maps form a subfactor planar
algebra, giving a subfactor realization for each $t$ \cite{GJS}. The factorization of the
generator through the tensor unit algebra of $\GrVec_\Pi^{\omega_t}$ marks the intermediate
algebra.

\begin{proposition}\label{pr:twist}
The standard invariant $\mathcal G_t$ admits a realization by a Markov cell exactly when
$t\in\Q$. The weighted standard graph pair $(\Gamma,\Gamma')$ is independent of $t$.
There exists a finite column $n$ such that all rational parameters give
isomorphic two-row diagrams through column $n-1$, whereas their two-row
diagrams through column $n$ represent countably infinitely many isomorphism
classes.
\end{proposition}
\begin{proof}
The finite quotients in the construction below depend on the denominator of $t$, and so do the vertical inclusion matrices.

The translations by $v_1=(0,2,2)$, $v_2=(2,0,2)$ and $v_3=(2,2,0)$
belong to $\Lambda$, and $\det(v_1,v_2,v_3)=16$. In the bar complex
the alternating sum of the six permutations of $[v_1|v_2|v_3]$ is a
cycle, since the translations commute. The value of $[\omega_t]$ on
this cycle is $\exp(2\pi i\,96t)$. In any realization by a Markov cell one may transport the marked intermediate projection along
the lattice isomorphism. The orbit argument in the proof of
Proposition~\ref{pr:group} then gives $d[\omega_t]=0$ for some $d>0$.
Hence $96dt\in\Z$.

\smallskip\noindent\textit{Realization when $t=a/q$.}
Reduce $b_g$ modulo $3q$ and retain $R_g\in H$. Write $F$ for the
finite image. The determinant modulo $q$ depends only on this image,
so $\omega_t$ is the inflation of a normalized cocycle $\eta$ on $F$.
The images of $H$ and $K$ are isomorphic copies with trivial
intersection, since a nonidentity element of $K$ has two translation
coordinates equal to $2$. The subgroup trivializations thus descend
as well.

Let $D_j$ be the path algebra for length $j$ paths on the complete
bipartite graph with a copy of $F$ at each parity, starting at all the
even vertices. Its blocks, indexed by the last vertex, are of size
$|F|^j$. The inclusions extend at the right and the trace weights are
uniform. We first realize the scalar obstruction on this tower.
For $g,h,k,x,y\in F$ put
\[
 \beta(g,h;x)=\eta(g,h,x),\qquad
 r(g,h;x,y)=\beta(g,h;x)/\beta(g,h;y).
\]
The cocycle identity reads
\[
 \beta(g,h;kx)\beta(gh,k;x)
   =\eta(g,h,k)\beta(g,hk;x)\beta(h,k;x).
\]
Consequently $r$ is a two-cocycle for left translation on $F^2$.
On each orbit choose a representative $p_*$ and put
$v_g(lp_*)=r(g,l;p_*)$, where the notation $r(g,l;p_*)$ uses the
two entries of $p_*$. The action is free and
\[
        v_g(hp)v_h(p)=r(g,h;p)v_{gh}(p).
\]
Give an edge $x\to y$ the phase $v_g(x,y)$ if its source is even
and $\overline{v_g(y,x)}$ if its source is odd. For a path $p$ let
$v_g(p)$ be the product over its edges. On matrix units define
\[
 \alpha_g(E_{p,p'})=v_g(p)\overline{v_g(p')}E_{gp,gp'}.
\]
The maps preserve all inclusions and right-end Jones projections,
since the phases of a backtrack cancel. Telescoping along $p$
and cancelling the common endpoint for $p,p'$ gives
\[
 \alpha_g\alpha_h=\operatorname{Ad}(u_{g,h})\alpha_{gh},\qquad
 u_{g,h}(ghx)=\beta(g,h;x),\qquad u_{g,h}\in D_0=\C^F.
\]
Here $D_0$ acts on the initial vertex and
\[
 u_{g,h}u_{gh,k}=\eta(g,h,k)\alpha_g(u_{h,k})u_{g,hk}.
\]
This agrees with the subgroup multiplication convention above. The reciprocal convention
conjugates all phases. For $J=H,K$,
$u_{g,h}/a_J(g,h)$ is an ordinary two-cocycle with values in $\mathcal U(D_0)$.
It is a coboundary on each free $J$-orbit in $F$ by the same orbit-representative
formula. Perturbing the lifts by the resulting diagonal unitaries gives implementers
$a_J(g,h)1$, hence genuine subgroup actions with the prescribed multiplication
data. The perturbations are normalized at $1$ and preserve the Jones projections.

Choose an injective character $\chi:\Lambda\to\T$ and let $V=\operatorname{Ind}_\Lambda^{\Pi}\chi$.
This four-dimensional representation is projectively faithful. Indeed $H$ acts regularly
on the four cosets. A translation $v$ acting by a scalar satisfies $\chi(Rv)=\chi(v)$
for all $R\in H$, hence $v\in\Lambda^H=\{0\}$ by injectivity.

For $V_j=V\otimes\bar V\otimes\cdots$ with $j$ alternating factors, put
\[
        B_j=D_j\otimes\End(V_j),\qquad S=\Big(\bigcup_j B_j\Big)'' .
\]
Use the lifts through $F$ on $D_j$ and the genuine tensor action on $\End(V_j)$.
Both preserve the horizontal Jones projections. If $g\ne1$, some $x\in\End(V)$ is moved
by $\operatorname{Ad}V(g)$. Its copies on successive odd legs form a central sequence
moved by a fixed positive $2$-norm, so $\Pi\to\operatorname{Out}(S)$ is injective.
The obstruction is the inflation of $\eta$, and the subgroup multiplications are those
specified above. Thus $S^H\subset S\rtimes K$ in the hyperfinite factor has invariant
$\mathcal G_t$ \cite[Introduction and \S4]{BDGR}.

Set $Q_j=B_j^H$ and $P_j=B_j\rtimes K$. The inclusions with rows
$Q_j\subset Q_{j+1}$ and $P_j\subset P_{j+1}$ form a commuting square, because
$E_{P_j}$ on $B_{j+1}$ is the equivariant expectation onto $B_j$.
Let $p\in D_0$ be the characteristic function of a transversal for
the left $H$-orbits of $F$ and put $p_h=\alpha_h(p)$. These
projections partition $1$ and, for $x\in B_{j+1}$,
\[
      |H|\sum_{h\in H} E_{Q_{j+1}}(xp_h)p_h=x.
\]
Thus $B_{j+1}=Q_{j+1}\cdot B_j$ and
$P_{j+1}=Q_{j+1}\cdot P_j$.

Put $d=4|F|$. Each block of $B_j$ has size $d^j$ and each horizontal multiplicity is
four. Both subgroups act freely on the blocks. Taking fixed points or crossing by the
group gives
\[
 Q_j\cong\bigoplus_{H\backslash F}M_{d^j}(\C),\qquad
 P_j\cong\bigoplus_{K\backslash F}M_{|K|d^j}(\C).
\]
Indeed a free $K$-orbit gives the full matrix algebra on the sum of its block spaces.
Restriction gives horizontal multiplicities $4|H|$ and $4|K|$, respectively, and
vertical multiplicities $|Hf\cap Kf'|$. The vertical graph is connected since $H,K$
generate $F$. The minimal traces are $|H|/(|F|d^j)$ in $Q_j$ and $1/(|F|d^j)$ in
$P_j$, giving vertical index $|H||K|=16$.

The Jones projection at level $j+2$ in the $B$ tower implements both horizontal expectations
with Markov scalar $d^{-2}$. It commutes with the group unitaries, so the crossed-product
identity holds coefficientwise. The Markov trace identity gives faithful copies of the
basic constructions. Transposing the horizontal matrices gives the block sizes at $j+2$,
so these copies exhaust $Q_{j+2}$ and $P_{j+2}$.

The first two columns therefore form the required Markov cell.
Finite-group averaging identifies the lower limit with $S^H$, and finite Fourier expansion
identifies the upper limit with $S\rtimes K$.

\smallskip\noindent\textit{The graphs and the two rows.}
Fix an alternating tensor word and let $t$ run through $[0,1]$. At each internal subgroup,
balancing takes the range of the separability projection, obtained by averaging the adjacent
right and left actions. Its matrix entries in homogeneous bases are continuous in $t$,
since they involve only the associator and the subgroup cochains. These projections preserve
degree. Their restrictions to each grade have continuous integer-valued rank, hence constant
rank, so their ranges form vector bundles.

For endpoint subgroups $U,V$, the projection from the degree-preserving operators onto the
endomorphism algebra of the balanced word is
\[
 T\longmapsto \frac{1}{|U||V|}
     \sum_{u\in U,v\in V} L_u R_v\,T\, R_v^* L_u^* ,
\]
where $L_u,R_v$ are the endpoint actions on the word. Indeed the
associativity scalars in their multiplication and commutation
relations depend only on the degree, hence cancel on conjugating a
degree-preserving map. This is consequently the product of two
commuting averaging projections. Inclusions in the two directions
are induced by tensoring with an identity on the appropriate side.
The traces and Jones projections are obtained by contraction with
the standard evaluation and coevaluation maps. In homogeneous bases
these are the duality maps of the graded lines and of the two
normalized subgroup algebras. All these operations depend
continuously on the finitely many phases involved.

Locally trivialize the word spaces for a fixed finite horizontal chain. On its terminal
word space there are only finitely many unitary orbits of chains of the given dimensions. The successive inclusion multiplicities and the terminal representation determine the
orbit. The orbits are compact and disjoint, so the continuous family stays locally in one
orbit. Local sections of the unitary homogeneous space then give continuous choices of
minimal block projections $p(t)$.

Fix a degree $j$. For rational $t$, Proposition~\ref{pr:trace} and the realization by a Markov cell put $\tau_t(p(t))$ in a finite set depending only on $j$ and the index $16$.
By density and continuity the same holds for every $t$, so the trace is locally constant.
The reflected labels are locally constant as well, since they are ranks of corners by
continuous Jones projections. Connectedness gives constant weighted truncations on
$[0,1]$. The finitely branching tree of their rooted isomorphisms gives an isomorphism
of the full weighted standard graph pairs for any two parameters.

On marking the intermediate projection, the standard invariant
recovers the pointed category at the intermediate, hence
$\Pi$ and $[\omega_t]$ up to group automorphism. Indeed the subalgebra
object cut out by the projection and its bimodules recover this
category as in the proof of Proposition~\ref{pr:group}.
The value $\exp(2\pi i\,96t)$ gives continuum many cohomology
classes. Since $\Pi$ is finitely generated and countable,
$\operatorname{Aut}(\Pi)$ is countable. Forgetting the marking
therefore still gives continuum many standard invariants, since each
irreducible finite-index inclusion has only finitely many
intermediate subfactors \cite{Wa}, corresponding to its
intermediate projections \cite{Bi}.

The first two rows with their indexed Jones projections determine the standard lattice
\cite[Propositions~1.4 and~2.2]{Axiomat}. For two parameters let $I_j$ be the compact
space of trace-preserving isomorphisms of their marked diagrams through column $j$.
If each $I_j$ is nonempty, the compatibility conditions in $\prod_j I_j$ are closed and
have the finite intersection property, by restricting an isomorphism at the largest column
in any finite list. The resulting compatible family identifies the standard lattices.

Thus there is a least column $n$ whose type varies on $[0,1]$. In local continuous
orthonormal frames, the structure tensors through $n$ define a continuous map to their
orbit space under the compact product of unitary change-of-basis groups. The map is
independent of the frames, and the orbit space is Hausdorff. Its image is connected with
at least two points, hence infinite. The rational parameters have dense image there,
so they give countably infinitely many types through $n$. By minimality of $n$ they all
give the same type through $n-1$.
\end{proof}

\end{document}